\documentclass{amsart}                                                                            
\usepackage[utf8]{inputenc}
\usepackage{amssymb}
\usepackage{amsmath}
\usepackage{amsthm}
\usepackage{bussproofs}
\usepackage{bussproofs-extra}
\usepackage{harpoon}
\usepackage{relsize}
\usepackage[inline]{enumitem}

\newtheorem{definition}{Definition}
\newtheorem{theorem}{Theorem}
\newtheorem{proposition}{Proposition}
\newtheorem{corollary}{Corollary} 
\newtheorem{lemma}{Lemma}

\newtheoremstyle{normalexample}
  {\topsep}    
  {\topsep}    
  {\normalfont}  
  {}           
  {\normalfont}  
  {.}          
  { }         %
  {}           
\theoremstyle{normalexample}
\newtheorem{exmp}{Example}

\newenvironment{example}[1]
    {\textbf{#1}\begin{minipage}[t]{0.87\linewidth}\begin{enumerate}[nosep,leftmargin=17pt]}
    {\end{enumerate}\end{minipage}}

\newcommand{\op}[2]{\ensuremath{\mathbf{#1}_{#2}}}
\newcommand\mydots{\makebox[1em][c]{.\hfil.\hfil.}}
\newcommand\mydotss{\makebox[1em][c]{\hfil.\hfil.\hfil}}

\newcommand{\g}[2]{\widetilde{\mathbf{#1}}_{#2}}

\providecommand{\logic}[1]{\ensuremath{\mathsf{#1}}}
\providecommand{\system}[1]{\ensuremath{\mathcal{G}\mathsf{#1}}}

\newcommand {\ra}{\rightarrow} 
\newcommand {\Ra}{\Rightarrow}

 \newcommand{\tmfrml}[2]{\ensuremath{#1{:}#2}}

\newcommand{\mathtightdots}{\mathinner{.\mkern0.3mu.\mkern0.3mu.}}

\title[Logic of Proofs for Sequent Calculus]{A proof-theoretic generalization of the Logic of Proofs to sequent calculus}
\author{Ren-June Wang
}
\address{Department of Philosophy, 
 National Chung-Cheng University}
 \email{wrenjune@outlook.com}
\subjclass[2020]{Primary 03F03; Secondary 03B45, 03F07}   
\keywords{proof theory, modal logic, sequent calculus, structure of proofs,\\ \hspace*{13pt} realization}
\date{December 3, 2026}

\begin{document}
\maketitle
\begin{abstract}
We introduce $\mathsf{LGP(S4)}$, in which proof terms correspond to Gentzen-style sequent proofs, in contrast to  Artemov's Logic of Proofs $\mathsf{LP}$, whose proof terms we read as reflecting the structure of Hilbert-style proofs. 
Our proof system, $\mathcal{G}\mathsf{LGP(S4)}$, is a cut-free Gentzen-style sequent system, consisting of rules operating on sequents carrying terms that encode the structure of their proofs. We show that $\mathcal{G}\mathsf{LGP(S4)}$ enjoys  the subformula and subterm properties, and prove the decidability of $\mathsf{LGP(S4)}$. Furthermore, $\mathsf{LGP(S4)}$, like $\mathsf{LP}$, internalizes its own proofs and realizes $\mathsf{S4}$, both in strengthened forms. In particular, we demonstrate that cut-free 
 $\mathsf{S4}$ sequent proofs can be realized directly, rule by rule, by proofs in $\mathcal{G}\mathsf{LGP(S4)}$. This realization process readily extends to $\mathsf{LGP}$ counterparts of other modal logics and  their sublogics, including their intuitionistic and substructural variants. 
\end{abstract}

\section{Introduction}
 The language of Artemov's \logic{LP} extends ordinary sentential logic by having formulas of the form \tmfrml{t}{A} as additional primitives, where \(A\) is a formula, and \(t\) is  a \emph{ proof term}, or simply a \emph{term}. Proof terms are themselves built up from \emph{term variables}, \emph{constants}, and \emph{proof-term operators}. The language resembles that of modal logic, with  infinitely many recursively generated terms playing the role of modal operators.  
Deductively, \logic{LP}  is presented as a  Hilbert-style, axiomatic system, consisting of several axiom schemes  alongside a few inference rules, including \emph{modus ponens}. The close correspondence between the system of \logic{LP} and  that of \logic{S4} is readily apparent. Every \logic{S4} axiom has an  \logic{LP} counterpart, if one  ignores the internal structure of proof terms and  identifies all terms with a single modal operator.  

 \logic{LP} was introduced as the Logic of Proofs,  formalizing reasoning about formal proofs in Peano Arithmetic \logic{PA} \cite{artemov1995operational,artemov2001explicit}, and now is more  commonly viewed as a system in the family of justification logics  \cite{artemov_fitting_2019,kuznets2019logics}. 
As a logic of justification,  \logic{LP} admits a later developed semantics that augments the possible world semantics for \logic{S4}, according to  which \tmfrml{t}{A} is read as  ``\(t\) \emph{is a justification for} \(A\)'' \cite{MF05}. This augmentation yields an interpretation of \logic{LP} compatible with the epistemic reading of \logic{S4},   thereby contributing to the broader logical study of the cognitive states of rational agents.   
By contrast, when \logic{LP} was first introduced, it was accompanied with an arithmetic semantics that associates its language with the apparatuses of \logic{PA}. Each term  is mapped to a natural number, and \tmfrml{t}{A} corresponds to a  \(\mathsf{PA}\) formula asserting that  \(t\) codes a proof of the \(\mathsf{PA}\) formula associated with  \(A\). The proof-term operators, $\cdot$ (binary), $!$ (unary), and $+$ (binary), are associated with  numerical-valued functions that map codes of proofs to the codes of constructed proofs.   

In a broader perspective,  \(\mathsf{LP}\) was introduced as an intermediate system providing  constructive arithmetic semantics for intuitionistic logic. It starts from G\"odel's  
  proposal \cite{God33}\nocite{Feferman19862003}, in which he interpreted the \logic{S4} modal operator   in terms of provability, and showed that every intuitionistic theorem can be translated into a theorem of \logic{S4}.  
Given that \(\mathsf{LP}\)  admits  an arithmetic interpretation, 
   a bridge between \(\mathsf{LP}\) and  \(\mathsf{S4}\)  completes the program. The bridge, known as the Realization Theorem, 
 becomes a hallmark of the study of \logic{LP}. It 
 states that every $\mathsf{S4}$ theorem can be transformed into an $\mathsf{LP}$ theorem by substituting for each modal occurrence in the $\mathsf{S4}$ theorem an appropriate $\mathsf{LP}$ term. 

Thus, formal semantics  has played an integral role in the development of \logic{LP} so far.  Practical applications rely on formal semantics that align with the intended reading.   
In particular, the requirement of an arithmetical semantics motivated the introduction of  \logic{LP}, and influenced the choice of the proof-term operators so that \logic{PA} proofs and their constructions could be represented  arithmetically \cite{Artemov2001}. 
Nonetheless, in this paper we suggest that \logic{LP} has a robust proof-theoretic interpretation that  appeals strictly to the system itself,  without relying on extenral semantic   motivation. Instead, the formulation of the system and the design of the language, including the choice of the term operators, can be guided by purely syntactic considerations.

To begin with, the distinctive formulas of the form \tmfrml{t}{A} should remind us of typed terms. Indeed, if we  choose suitable term constants 
and read formulas as types, then the language of \logic{LP} extends  that of typed Combinatory Logic \logic{CL},
and  typed \logic{CL} terms can be constructed within \logic{LP}. Every  legitimately constructed typed \logic{CL} term \(t{:}A\) is an \logic{LP} theorem.\footnote{More precisely, the Curry-style type-assignment system of \logic{CL}  is a subsystem of \logic{LP}  \cite{hindley2008lambda,sep-logic-combinatory}.}
 Since \logic{LP} has a richer language, including the sentential connectives, the logical relations governing the construction of  typed \logic{CL} terms are furthermore expressible in \logic{LP}. For example, the following \logic{LP} axiom, which corresponds to \logic{S4}'s  \logic{K} axiom,  
\begin{equation*}
    \tmfrml{s}{(A\rightarrow B)}\rightarrow(\tmfrml{t}{A}\rightarrow\tmfrml{s{\cdot}t}{B})\label{eq:K} \tag{\(\star\)}
\end{equation*}
expresses \logic{CL} term formation by application. In \logic{LP}, formulas of the form \tmfrml{t}{A}  can be nested; that is, \(A\) itself may contain subformulas of the same form. For some term  \(c\), the following is also an \logic{LP} theorem:
\begin{equation*}
    c:(\tmfrml{s}{(A\rightarrow B)}\rightarrow(\tmfrml{t}{A}\rightarrow\tmfrml{s{\cdot}t}{B})) \label{eq:intK} \tag{\(\star\star\)}
\end{equation*}
However, in the setting of Combinatory Logic, it is not directly clear how this theorem can be understood. 

According to the Curry-Howard isomorphism \cite{curry1958combinatory,Howard1980}, \logic{CL} terms can be understood as representing Hilbert-style proofs and types as formulas. This suggests that \logic{LP} can likewise be regarded as a logic for reasoning about the construction of Hilbert-style proofs, with terms representing those proofs. In the presence of the sentential connectives, axiom (\ref{eq:K}) makes explicit the logical relation involved in  proof construction via modus ponens. From this perspective, (\ref{eq:intK}) is also immediately  intelligible. Since (\ref{eq:K})  is an \logic{LP} theorem stating a principle of proof construction, it possesses an \logic{LP} proof as well, a fact that is itself
expressible as (\ref{eq:intK}) and provable in \logic{LP}. More generally, \logic{LP} is a system capable of reasoning about its own proofs.  This is best illustrated by the Internalization Property of \logic{LP}, which states that  
for any provable formula \(A\), whether it consists simply of sentential letters, or contains  formulas of the form \(s{:}B\)  expressing   relations between proofs and formulas, there exists a term \(t\)  such that $t{:}A$ is also provable. The proof of the property further provides an explicit procedure for constructing such a term \(t\) from a proof of \(A\), in particular with the aid of the operator $!$. 

This is the reading of \logic{LP} that we advocate. Terms represent Hilbert-style proofs, 
and \tmfrml{t}{A} expresses that \(t\) is a proof of \(A\). Furthermore,   as a Hilbert-style system itself, \logic{LP} can reason about its own proofs,  and finally, the proof operator $+$ enables the formation of \emph{combinations of proofs} for further reasoning.   
The choice of these term operators, which in one way or another connect to the construction of Hilbert-style proofs, is not arbitrary. The available  operators are constrained by the requirement  of satisfying the Realization Theorem. 
Note that the Realization Theorem is syntactic in nature. It requires a transformation from \logic{S4} theorems to  \logic{LP} theorems. Hence, \logic{LP} can be understood as a product of a syntactic program serving dual purposes. It is designed to reason about the construction of Hilbert-style proofs, particularly its own, and it provides the machinery needed to realize its modal logic counterpart.   

A consistent proof system capable of  reasoning about its own proof construction is uncommon, even though there are systems where terms can be interpreted as proofs, such as in various type systems.
A notable feature of such an internalizable system is that the distinction between proofs and theorems becomes blurred, as information about the system's proofs is also buried in its theorems.  
The Realization Theorem, on the other hand, adds another dimension to our understanding of  modal logic.
When a modal operator occurs in an \logic{S4} theorem, it possesses an underlying structure  that is made explicit in \logic{LP}. Conceptually, the Realization Theorem provides a satisfactory answer to G\"odel's suggestion that the \logic{S4} modality can be viewed as provability. It shows that an apparently non-structural modal operator in an \logic{S4} theorem can be understood as implicitly  existential over proofs, and is realized by a term representing a proof in a specific proof formalism.   

Moreover, the Internalization Property and the Realization Theorem are key to the success of \logic{LP}'s major applications. 
A central step in the proof of G\"odel's Incompleteness Theorem rests on \logic{PA}'s ability to reason about its own proofs; similarly, in the study of justification, an agent's capability to reason about its own justificatory processes is a modest requirement of rationality. Hence, a version of the Internalization Property is essential if a formal system is to reason about proofs in \logic{PA}  or model a rational agent's justifications. In turn, the Realization Theorem provides  a formal account of the connections between provability and proofs, and between knowledge and justification. The latter connection has long been a central concern of traditional epistemology.  
 
\logic{LP}, therefore, can be regarded as the product of a syntactic program for Hilbert-style proof. This interpretation naturally suggests generalizing the program to  other proof formalisms. In this paper, we 
 pursue this direction by extending 
the program to Gentzen-style sequent proofs. The result is the logic \logic{LGP(S4)}.
 \logic{LGP(S4)}, like \logic{LP}, extends ordinary sentential logic with formulas
of the form \tmfrml{t}{A} as additional primitive, but its proof terms are built 
from a different set of operators. These operators reflect sequent-style inference rules, in particular
those corresponding to the rules
for classical sentential logic.  
\logic{LGP(S4)}  comes with a distinctive proof system, called \system{LGP(S4)}, obtained by modifying a cut-free Gentzen-style sequent calculus for \logic{S4}. A notable feature of the system is that every sequent in a proof  carries a proof term  that traces the construction of the proof. As a cut-free system, 
\system{LGP(S4)} satisfies the subformula and subterm properties, 
 adapted to account for formulas involving $+$, which is still retained to combine proofs 
in order to realize \logic{S4}. We further establish the decidability of both \logic{LGP(S4)} 
and \system{LGP(S4)}. 

We then show that \system{LGP(S4)} can, as expected, reason about the construction of its own proofs and realize \logic{S4}.  
 Moreover, working with sequent proofs enables us  to establish  stronger forms of the Internalization Property and the Realization Theorem. The latter is  another motivation for developing 
 \logic{LGP(S4)}. Note that the Hilbert-style proof systems of 
\logic{LP} and \logic{S4} are parallel to each other with respect to their axioms. It is natural to expect that this parallelism readily extends to proofs, from which realization at the theorem level would follow directly. However, it is shown in \cite{wang2014non} that this is not the case. There exist  \logic{S4} proofs  whose \logic{LP} counterparts cannot be obtained directly. 
Consequently, even though \logic{LP} was introduced as a Hilbert-style proof system, the first constructive proof of the Realization Theorem was obtained  by making a detour through cut-free Gentzen-style \logic{S4} proofs  \cite{Artemov2001}.

Nonetheless, our introduction of \system{LGP(S4)} is indeed inspired by  this first constructive proof. We  show that, given a cut-free proof in a sequent calculus for \logic{S4}, one can assign suitable proof terms to every occurrence of the modal operator in the \logic{S4} proof such that 
replacing each occurrence with its corresponding term yields a \system{LGP(S4)} proof.
We call the existence of such a realization procedure  the \emph{Proof Realization Theorem}, while the original result is referred to as the \emph{Theorem  Realization Theorem}. 
Since the Proof Realization Theorem is established in a modular way, with axioms realized by axioms and rules by rules, the method extends straightforwardly to other modal logics, such as \logic{K} and \logic{T}, provided their modal rules have \logic{LGP} counterparts. Furthermore, the result transfers directly to any subsystems obtained by dropping axioms and rules or restricting their application, including intuitionistic and various substructural variants of these modal logics. 

Henceforth, we omit the parameter \logic{S4}  and write simply  \logic{LGP} and  \system{LGP}  whenever no confusion can arise, such as when no comparison with other modal logics is being made. \system{LGP} should not be confused with existing sequent systems for \logic{LP} and its extensions, where terms still correspond to Hilbert-style proofs, and new proof-term operators are introduced in response to additional modal axioms. Sequent systems featuring formulas of the form \(t{:}A\) can also be found in the literature, yet in most cases, the terms are \(\lambda\)-terms or their extensions; earlier work such as \cite{curry1958combinatory,dyckhoff1999permutability,herbelin1994lambda} 
 focuses mainly on the  relationship between sequent proofs and natural deduction.
More closely related to \logic{LGP} are several explicit counterparts of \logic{S4} introduced  in   early work on the Logic of Proofs \cite{Bre01} for the specific purpose of investigating realization for certain modal sublogics.  Like \logic{LGP},  these systems use terms to represent sequent proofs; however,  their underlying sequent calculus for \logic{S4} differs   from that used here, as does their proof-term syntax.   

The remainder of this paper is organized as follows. Section 2 briefly reviews $\mathsf{LP}$. In Section 3, we introduce the logic  
 \logic{LGP(S4)} and its sequent system \system{LGP(S4)}, whose  logical properties are established in Section~\ref{properties}. Sections 5 and 6 establish the the Internalization Property and the Realization Theorem, respectively. Finally, Section 7 concludes with directions for future work.
 
 \section{$\mathsf{LP}$}\label{LP} 
The formulas \(A, B\) and terms \(s,t\) of \logic{LP} have the  following grammar:\\[4pt] 
\(A,B {:}= p\mid \neg A\mid t{:}A\mid A\wedge B\mid A\vee B\mid A\rightarrow B\)\\[2pt]
\(s, t {:}= x\mid c \mid {!}t\mid s\cdot t\mid c+t\)\\[4pt]
where \(p\) is a \emph{sentential letter}, \(x\) a \emph{proof-term variable} and \(c\) a \emph{proof-term constant}. The system  $\mathsf{LP}$ is then defined as follows:\\[6pt]
Axioms:\\[2pt]
A0 Finite set of axiom schemes for classical logic. \\[2pt]
A1 \(t{:}A\rightarrow A\)\\[2pt]
A2 $s{:}(A\ra B)\ra (t{:}A \ra s{\cdot}t{:}B)$\\[2pt]
A3 $t{:}A\ra !t{:}t{:}A$\\[2pt]
A4 \(s{:}A\rightarrow(s{+}t){:}A\), \(t{:}A\rightarrow(s{+}t){:}A\)\\[4pt]
Rules of inference\\[2pt]
R1 \(A\rightarrow B, A\vdash B\)\\[2pt]
R2 \(A\vdash c{:}A\), if \(A\) is an axiom A0-A4, and \(c\) a proof term constant
 
\vspace{6pt}

Let \(\textbf{k}\) and \(\textbf{s}\)  be two constants, then 
\begin{center}
   {\small  $\textbf{k}{:}(A{\ra} (B{\ra} A))$\ \ and\ \ $\textbf{s}{:}((A{\ra }(B{\ra} C))\ra ((A{\ra} B){\ra}(A{\ra} C)))$}
\end{center}
are \logic{LP} theorems and so are every typed \logic{CL} term.

When viewing \logic{LP} terms as Hilbert-style proofs, these examples illustrate how the construction of terms reflects the construction of proofs. If \(s\) stands for a proof \(\mathcal{D}_1\) of \( A{\rightarrow}B\) and \(t\)   for  \(\mathcal{D}_2\) of \(A\),  then \((s{\cdot} t)\) represents the proof:
\(\mathcal{D}_1, \mathcal{D}_2, A{\rightarrow} B, B \).
A term \(!(s\cdot t)\) can be understood as an  abbreviation of \(c\cdot(!s\cdot !t) \), where \(c\) is a constant. Hence, if  \(!s\) represents a proof \(\mathcal{D}_1\) of \(s{:}(A\rightarrow B)\) and  \(!t\) represents a proof \(\mathcal{D}_2\) of \(t{:}A\), then \(!(s\cdot t)\) represents the proof: \(\phi,\mathcal{D}_1,\mathcal{D}_2,t{:}A\rightarrow (s\cdot t){:}B, (s\cdot t){:}B\), where \(\phi\) is an A2 axiom. The function of \(+\) is discussed later. \\[4pt] 
The formal statement of the \emph{Internalization Property} is: 
\begin{center}
    If $\vdash A$, then $\vdash t{:}A$ for some $t$ without variables. 
\end{center}
In \logic{LP}, it can be generalized:  
\begin{lemma}[Lifting Lemma]
If $t_1{:}A_1,\ldots,t_n{:}A_n\vdash B$, then there is a term $t$ with variables only from $t_1,\ldots,t_n$ such that $t_1{:}A_1,\ldots,t_n{:}A_n\vdash t{:} B$.
\end{lemma}
\noindent It is proved by induction on a proof of \(B\) from \(t_1{:}A_1,\ldots,t_n{:}A_n\). As it stands, the system is naturally built up for this inductive proof. Axiom A3  handles the case in which \(B\) has the form 
\(s{:}C\) (including the assumption case), rule R2 the case in which \(B\) is an axiom instance, and axiom  A2 the remaining case in which \(B\) is derived by \emph{modus ponens}. 

\vspace{4pt}

By an $\mathsf{LP}$-\emph{realization} of a modal formula $A$, we mean an assignment of $\mathsf{LP}$ terms to all the occurrences of the modal operator in $A$. For a realization \(r\), let 
 $A^r$ denote the formula obtained from $A$ under  $r$. The polarity of occurrences of $\mathsf{LP}$ formulas is defined in the usual way.\footnote{
 The corresponding definition of polarity for \system{LGP(S4)} is given in Section~\ref{properties}.} Call a realization \emph{normal} if all negative occurrences of modality are realized by proof variables. 
\begin{theorem}[Realization Theorem for $\mathsf{LP}$] 
For a modal formula $A$, $A$ is  provable  in $\mathsf{S4}$ if and only if there exists an \logic{LP}-realization \(r\) such that $A^r$ is  $\mathsf{LP}$ provable. Moreover, \(r\) can be chosen to be normal. 
 \end{theorem} 

Realization theorems of this type is an \emph{if and only if} statement and thus has two directions. The right-to-left direction, usually called the \emph{forgetful projection}, is straightforward.  Therefore, our discussion primarily focuses on the left-to-right direction. Normality is a welcome feature of the theorem. 
Roughly speaking, in an \logic{S4} theorem the negative and positive occurrences of the modal operator can be viewed as arguments and results, respectively. Under realization, this functional behavior becomes explicit: positive occurrences are replaced by proof terms whose internal structure specifies how the result is built from the input variables.       
\section{$\operatorname{\mathsf{LGP(S4)}}$ and its proof system}\label{proof_system}  
In what follows, with or without subscripts, the lowercase letters $s$, $t$, $u$, and $v$ denote proof terms, and $A$ and $B$ denote formulas. 
The letters $p$, \(q\)  range over sentential variables, and 
 \(c\) denotes an arbitrary constant. $\Gamma$ and $\Delta$ are finite sequences, not multisets, of formulas, and $\Gamma\Rightarrow\Delta$ expresses a sequent, where $\Gamma$ is the \emph{antecedent} and $\Delta$ the \emph{succedent}. We begin by presenting the system \system{LGP}; the language can  be inferred from the system. 
The most distinctive feature of \system{LGP} is that each sequent appearing in the system, that is, in the axioms and rules, is associated with a term  written as a superscript to the sequent. We call this term the \emph{exponent} of the sequent, and a sequent with exponent an \emph{exponential sequent}.
The system is presented as follows:

{\footnotesize
\begin{center}
 \textbf{Initial exponential sequent (axioms)}\\[2pt]
$A\Ra A\ \strut^{c}$\\[4pt]
\textbf{Structural Rules}\\
Exchange and Rotation\\[3pt]
\AxiomC{$A, B,\Gamma\Ra\Delta\ \strut^t$}
\UnaryInfC{$B, A,\Gamma\Rightarrow\Delta\ \strut^{\mathbf{E}_Lt}$}
\DisplayProof\hspace{8pt}
\AxiomC{$\Gamma\Ra\Delta,A,B\ \strut^t$}
\UnaryInfC{$\Gamma\Rightarrow\Delta, B,A\ \strut^{\mathbf{E}_Rt}$}
\DisplayProof\\[4pt]
\AxiomC{$A,\Gamma\Ra\Delta\ \strut^t$}
\UnaryInfC{$ \Gamma,A\Rightarrow\Delta\ \strut^{\mathbf{R}_Lt}$}
\DisplayProof\hspace{21pt}
\AxiomC{$\Gamma\Ra\Delta,A\ \strut^t$}
\UnaryInfC{$\Gamma\Rightarrow A,\Delta \ \strut ^{\mathbf{R}_Rt}$}
\DisplayProof\\[4pt]
Weakening and Contraction\\[3pt]
\AxiomC{$\Gamma\Ra\Delta\ \strut^t$}
\UnaryInfC{$A, \Gamma\Rightarrow\Delta\ \strut^{\mathbf{W}_Lt}$}
\DisplayProof\hspace{20pt}
\AxiomC{$\Gamma\Ra\Delta\ \strut^t$}
\UnaryInfC{$\Gamma\Rightarrow\Delta, A\ \strut ^{\mathbf{W}_Rt}$}
\DisplayProof\\[4pt]
\AxiomC{$A, A,\Gamma\Ra\Delta\ \strut^t$}
\UnaryInfC{$A, \Gamma\Rightarrow\Delta\ \strut^{\mathbf{T}_Lt}$}
\DisplayProof\hspace{20pt}
\AxiomC{$\Gamma\Ra\Delta,A,A\ ^t$}
\UnaryInfC{$\Gamma\Rightarrow\Delta, A\ \strut^{\mathbf{T}_Rt}$}
\DisplayProof\\[6pt]
\textbf{Logical rules}\\
Sentential connectives\\[3pt]
\AxiomC{$\Gamma\Ra\Delta,A\ \strut^t$}
\UnaryInfC{$\neg A, \Gamma\Rightarrow\Delta\ \strut^{\mathbf{N}_Lt}$}
\DisplayProof\hspace{62pt}
\AxiomC{$A,\Gamma\Ra\Delta\ \strut^t$}
\UnaryInfC{$\Gamma\Rightarrow\Delta, \neg A\ \strut^{\mathbf{N}_Rt}$}
\DisplayProof\\[3pt]
\AxiomC{$A, \Gamma\Ra\Delta\ \strut^t$}
\UnaryInfC{$A\wedge B, \Gamma\Rightarrow\Delta\ \strut^{\mathbf{J}^0_Lt}$}
\DisplayProof\hspace{18pt}
\AxiomC{$ B,\Gamma\Ra\Delta\ \strut^t$}
\UnaryInfC{$A\wedge B, \Gamma\Rightarrow\Delta\ \strut^{\mathbf{J}^1_Lt}$}
\DisplayProof\hspace{25pt}
\AxiomC{$\Gamma\Ra\Delta,A\ \strut^s$}\AxiomC{$\Gamma\Ra\Delta,B\ \strut^t$}
\def\defaultHypSeparation{\hskip .03in}\BinaryInfC{$\Gamma\Ra\Delta,A\wedge B\ \strut^{\mathbf{J}_Rst}$}
\DisplayProof\\[3pt]
\AxiomC{$A,\Gamma\Ra\Delta\ \strut^{s}$} \AxiomC{$B,\Gamma\Ra\Delta\ \strut^{t}$}
\def\defaultHypSeparation{\hskip .03in}\BinaryInfC{$A\vee B,\Gamma\Ra\Delta\ \strut^{\mathbf{A}_Lst}$}
\DisplayProof\hspace{20pt}
\AxiomC{$\Gamma\Ra\Delta, A\ \strut^{t}$}
\UnaryInfC{$\Gamma\Rightarrow\Delta, A\vee B\ \strut^{\mathbf{A}^0_Rt}$}
\DisplayProof\hspace{15pt}
\AxiomC{$\Gamma\Ra\Delta, B\ \strut^{t}$}
\UnaryInfC{$\Gamma\Rightarrow\Delta, A\vee B\ \strut^{\mathbf{A}^1_Rt}$}
\DisplayProof\\[3pt]
\AxiomC{$\Gamma\Ra\Delta, A\ \strut^{s}$}  \AxiomC{$B, \Pi\Ra\Sigma\ \strut^{t}$}
\def\defaultHypSeparation{\hskip .03in} \BinaryInfC{$A\ra B,\Gamma,\Pi\Ra\Delta, \Sigma\ \strut^{\mathbf{I}_Lst}$}
\DisplayProof\hspace{20pt}
\AxiomC{$A, \Gamma\Ra\Delta, B\ \strut^{t}$}
\UnaryInfC{$\Gamma\Rightarrow\Delta, A\ra B\ \strut^{\mathbf{I}_Rt}$}
\DisplayProof\\[4pt]
Proof-terms\\[4pt]
\AxiomC{$A,\Gamma\Ra\Delta\ \strut^{t}$}
\UnaryInfC{$ s{:}A, \Gamma\Rightarrow\Delta\ \strut^{\mathbf{L}t}$}
\DisplayProof\hspace{30pt}
\AxiomC{$\overrightharp{s}{:}\overrightharp{A} \Rightarrow B\ \strut^{t}$}
\UnaryInfC{$\overrightharp{s}{:}\overrightharp{A}\Rightarrow  \operatorname{App}(!\overrightharp{s}, t){:}B\ \strut^{!t}$}
\DisplayProof\hspace{3pt}\\[4pt]
\AxiomC{$\Gamma\Ra\Delta,s{:}A\ ^{t}$}
\UnaryInfC{$\Gamma\Rightarrow\Delta,(s+u){:}A\ \strut^{\mathbf{D}^0 t}$}
\DisplayProof\hspace{4pt}
\AxiomC{$\Gamma\Ra\Delta,u{:}A\ ^{t}$}
\UnaryInfC{$\Gamma\Rightarrow\Delta,(s+u){:}A\ \strut^{\mathbf{D}^1 t}$}
\DisplayProof\\[6pt]   
\end{center}}
In the rule involving \(!\), 
 $\overrightharp{s}$ and $\overrightharp{A}$ denote the sequences $s_1,\ldots,s_n$ and $A_1,\ldots,A_n$, respectively, $\overrightharp{s}{:}\overrightharp{A}=\{s_1{:}A_1,\ldots,s_n{:}A_n\}$, and $!\overrightharp{s}=\{!s_1,\ldots,!s_n\}$. The term   $\operatorname{App}(!\overrightharp{s},t)$, called the \emph{eigen-term} of the rule,  abbreviates  $(!s_n \cdot (!s_{n-1} \cdot (\dots (!s_1 \cdot t) \dots )))$; by convention, if \(n =0\) (i.e.\ $\overrightharp{s}$ is empty), then $\operatorname{App}(!\overrightharp{s},t)=t$.\\[4pt]
In each rule of  \system{LGP(S4)}, formulas explicitly displayed in the upper and lower sequents are called \emph{active} and \emph{principal}, respectively (for the  \(!\)-rule, the active and principal formulas are the succedents of the upper and lower sequents). Some remarks are in order. 
\begin{enumerate}
\item  Each rule has a unique term operator combining the premise exponent(s) to form the conclusion exponent. Except for one, these operators are written in boldface capitals, with subscripts \(R\) or \(L\) indicating whether the principal formula is in the antecedent or succedent.  
We also refer to rules by their corresponding term operators, including the \(!\)-rule.  
  \item To trace active and principal formulas throughout a deduction, formula positions are syntactically fixed by treating sequents as sequences rather than multisets. Accordingly, in each rule, active and principal formulas are restricted to outermost positions.   
\item Consequently, 
the exchange rules, \op{E}{L} and \op{E}{R},  operate only at the ends of a sequent, requiring   \op{R}{}-rules to enable arbitrary permutations.  Overall, setting aside the exponentials,  the propositional fragment of \system{LGP} is a cut-free version of  Gentzen's propositional \logic{LK}, with restricted exchange and  additional \op{R}{}-rules. 
\item Alternatively, multiset flexibility could be recovered by indexing term operators with numerical subscripts to indicate formula positions.  However, this would require infinitely many operators, whereas our design keeps the set of term operators finite.
\item The term operators $\cdot$, $!$, and $+$ from $\mathsf{LP}$ are retained in \system{LGP}. They play
a similar role in representing proof constructions, but for  Gentzen-style  rather than Hilbert-style proofs. In particular,  $\cdot$ does not represent  \emph{modus ponens}, yet something close to it (discussed below). 
  $\operatorname{App}$  is a useful abbreviation, not a primitive operator. If a term \(t\) is not a sum, it can be written in the form \(\operatorname{App}(\overrightharp{w},\, s)\), where \(\overrightharp{w}=\{w_1,\ldots, w_m\}\) for some \(0{\leq} m\) and \(\cdot\) is not the main operator of \(s\). 
\item The letters used for the term operators stand for the following: \textbf{E}xchange, \textbf{R}otation, \textbf{W}eakening, con\textbf{T}raction, \textbf{N}egation, con\textbf{J}unction, \textbf{A}lternation, \textbf{I}mplication, e\textbf{L}aboration, and a\textbf{D}dition. 
\end{enumerate}
 
The grammars of proof terms and formulas are given below:

\hspace*{-1.6cm}\vbox{\[\begin{split}
s,t{:}= &\ c\mid x\mid\\
 & \mathbf{E}_Lt\mid \mathbf{E}_Rt\mid\mathbf{R}_Lt\mid\mathbf{R}_Rt\mid
 \mathbf{W}_Lt\mid\mathbf{W}_Rt\mid\mathbf{T}_Lt\mid\mathbf{T}_Rt\mid\\
 &\mathbf{N}_Lt\mid\mathbf{N}_Rt\mid\mathbf{J}^0_Lt\mid\mathbf{J}^1_Lt\mid\mathbf{J}_Rst\mid\mathbf{A}_Lst\mid\mathbf{A}^0_Rt\mid\mathbf{A}^1_Rt\mid
 \mathbf{I}_Lst\mid\mathbf{I}_Rt\mid\\
 &\mathbf{L}t\mid\mathbf{D}^0t\mid\mathbf{D}^1t\mid\\
 &!t\mid s\cdot t\mid s+t
\end{split}\]}

\hspace*{-2.8cm}\vbox{\[
A,B{:}=p\mid\neg A\mid A\wedge B\mid A\vee B\mid A\ra B\mid t{:}A
\]}

\noindent  The outermost parentheses are usually omitted, and brackets may be used set apart a term and a formula, like in $[x]{:}\textup{A}$, in order to add the readability.  

\vspace{4pt}
 
\begin{definition}
A \emph{\system{LGP} deduction} (or a \emph{deduction in \system{LGP}) of an exponential sequent} \(\Gamma\Rightarrow\Delta\) \emph{with exponent} \(t\)
\emph{from assumptions} 
\(\Gamma_1\Rightarrow\Delta_1,\ldots,\Gamma_n\Rightarrow\Delta_n\)
\emph{with respective exponents} \(s_1,\ldots,s_n\) is a tree of exponential sequents such that 
\begin{enumerate}
    \item its \emph{endsequent} is \(\Gamma\Rightarrow\Delta\,^t\),    (and \(t\) is  the \emph{exponent of the deduction});
    \item each leaf is an initial sequent or an assumption \(\Gamma_i\Rightarrow\Delta_i\);
    \item every non-leaf sequent, together with the node(s) immediately above it, forms an instance of an inference rule of \system{LGP}.
\end{enumerate}
\end{definition}
When the context is clear, we often refer to an exponential sequent simply as a sequent (e.g., in initial sequent, upper sequent, or endsequent).
In a deduction, the exponent of the lower sequent of an inference rule is also called \emph{the exponent of the rule}, and the outermost proof-term operator of this exponent is called the \emph{term operator of the rule}.   

Two sequents are \emph{schematic} if they have the same number of antecedent formulas and the same number of succedent formulas.  This is equivalent to saying that they are substitutional instances of a sequent of distinct sentential letters \(p_1,\ldots,p_n\Rightarrow q_1,\ldots, q_m\). A deduction is \emph{schematic} if   any two leaf exponential sequents sharing the same exponent have schematic underlying sequents.  Intuitively, since exponents represent sequent proofs and the underlying sequents are the sequents being proved, this condition is  natural and minimal. In this paper,   unless stated otherwise,  deductions are assumed to satisfy this minimal requirement of being schematic. 

\begin{definition}
   A sequent  \(\Gamma{\Rightarrow}\Delta\) is said to be \emph{provable in} \logic{LGP} \emph{from assumptions} \(\Gamma_1\Rightarrow\Delta_1,\ldots,\Gamma_n\Rightarrow\Delta_n\), written  
   \[\Gamma_1{\Rightarrow}\Delta_1,\ldots,\Gamma_n{\Rightarrow}\Delta_n\vdash_{\logic{LGP}}\Gamma{\Rightarrow}\Delta,\]
   if, for some variables \(x_1,\ldots,x_n\) and some term \(t\), there is a deduction
of  \(\Gamma\Rightarrow\Delta\) with exponent \(t\) from \(\Gamma_1\Rightarrow\Delta_1,\ldots,\Gamma_n\Rightarrow\Delta_n\) with respective exponents \(x_1,\ldots,x_n\).
  
In particular, we say that a formula \(A\) is \logic{LGP}-\emph{provable} or a \emph{theorem of} \logic{LGP} if \(\vdash_{\logic{LGP}}\Rightarrow A\). 
\end{definition}

In this work, we treat \emph{deduction}, \emph{derivation}, and \emph{proof} as interchangeable in informal contexts; formally, however, \emph{deduction} (or \emph{deduction tree}) refers specifically to a tree of exponential sequents.
Here are two examples of \system{LGP} deductions. Double lines indicate several inference steps. Subscripts such as \(p, q\) on proof constants are not part of the formal language and are added for readability.
\begin{exmp}\label{4axiom}
\[\AxiomC{$p\Ra p\ \strut^{c_p}$}
\UnaryInfC{$x{:}p\Ra p\ \strut^{\mathbf{L}c_p}$}
\UnaryInfC{$x{:}p\Ra (!x\cdot\mathbf{L}c_p){:}p\ \strut^{!\mathbf{L}c_p}$}
\UnaryInfC{$x{:}p\Ra(!x\cdot{!\mathbf{L}c_p}){:} (!x\cdot\mathbf{L}c_p){:}p\ \strut^{!!\mathbf{L}c_p}$}
\UnaryInfC{$\Ra x{:}p\ra(!x\cdot!\mathbf{L}c_p){:} (!x\cdot\mathbf{L}c_p){:}p\ \strut^{\mathbf{I}_R!!\mathbf{L}c_p}$}\DisplayProof\] 
\end{exmp}
\begin{exmp}
  \begin{small}
\[\AxiomC{}
\doubleLine
\UnaryInfC{$p\ra q, p\Ra q\ \strut^b$}
\UnaryInfC{$x{:}(p\ra q), p\Ra q\ \strut^{\mathbf{L}b}$}
\UnaryInfC{$p, x{:}(p\ra q)\Ra q\ \strut^{\mathbf{E}\mathbf{L}b}$}
\UnaryInfC{$y{:}p, x{:}(p\ra q)\Ra q\ \strut^{\mathbf{L}\mathbf{E}\mathbf{L}b}$}
\UnaryInfC{$y{:}p, x{:}(p\ra q)\Ra [(!y\cdot(!x\cdot\mathbf{L}\mathbf{E}\mathbf{L}b))]{:}q\strut^{!\mathbf{L}\mathbf{E}\mathbf{L}b}$}
\doubleLine
\UnaryInfC{$\Ra x{:}(p\ra q)\ra(y{:}p\ra [!y\cdot(!x\cdot\mathbf{L}\mathbf{E}\mathbf{L}b)]{:} q)\ \strut^{\mathbf{I}_R\mathbf{I}_R!\mathbf{L}\mathbf{E}\mathbf{L}b}$}\DisplayProof\]
\end{small}  
 
\end{exmp}

\noindent where \(b\) is \(\op{I}{L}c_pc_q\). These  examples demonstrate that the two explicit counterparts of \logic{S4} axioms, \(  x{:}p\ra(!x\cdot!\mathbf{L}c_p){:} (!x\cdot\mathbf{L}c_p){:}p\) and \(x{:}(p\ra q)\ra(y{:}p\ra [!y\cdot(!x\cdot\mathbf{L}\mathbf{E}\mathbf{L}b)]{:} q)\), are theorems of \logic{LGP}.

Terms occurring in the underlying sequent of an exponential sequent are called \emph{interior terms}, as opposed to the exponents. In a formula \(t:A\), the term \(t\)  is called the \emph{front term}.   
Formula occurrences  in a  \system{LGP} deduction are \emph{related} in the standard proof-theoretic manner, and term occurrences are related analogously. In
particular, an application of the \(!\)-rule relates the exponent of the upper sequent to an interior term of the lower sequent, where it appears as a subterm of  the front term in the principal formula. Thus, in  Example~2, the interior occurrence of \(\op{L}{}\op{E}{}\op{L}{}b\) in the underlying sequent of the endsequent is related to the  occurrence of \(\op{L}{}\op{E}{}\op{L}{}b\) in the exponent, whereas in  Example~1,  both interior occurrences of \(\op{L}{}c_p\) in the underlying sequent are related to the \(\op{L}{}c_p\) in the exponent.

Clearly,  the structure of terms in  \system{LGP} reflects the structure of proof. We may regard  \system{LGP} as consisting of two subsystems: a proof system for sequents and a system of term formation. These two subsystems run in parallel, in the sense that every rule of the proof system  has a corresponding rule of term formation, and they interact only when the \(!\)-rule is applied. As to the operator \(\cdot\), it can be understood as simulating what cut can do in a system without cut.  
Let 
\begin{prooftree}
   \AxiomC{$\Gamma\Ra\Delta, A\ \strut^{s}$}  \AxiomC{$A, \Pi\Ra\Lambda\ \strut^{t}$}
\def\defaultHypSeparation{\hskip .03in} \BinaryInfC{$\Gamma,\Pi\Ra\Delta, \Lambda\ \strut^{\mathbf{C}st}$} 
\end{prooftree}
be the cut rule. Compare the following two deductions and their endsequents:\\[2pt] 

{\footnotesize
\AxiomC{$\Ra A_n\ \strut^{x_n}$}
\UnaryInfC{$\Ra x_n{:}A_n\ \strut^{!x_n}$}
\AxiomC{$\Ra A_2\ \strut^{x_2}$}
\UnaryInfC{$\Ra x_2{:}A_2\ \strut^{!x_2}$}
\AxiomC{$\Ra A_1\ \strut^{x_1}$}
\UnaryInfC{$\Ra x_1{:}A_1\ \strut^{!x_1}$}
\AxiomC{$x_1{:}A_1,\ldots,x_n{:}A_n\Rightarrow B\ \strut^{t}$}
\BinaryInfC{$x_2{:} A_1,\ldots,x_n{:} A_n\Rightarrow B\ \strut^{\mathbf{C}!x_1t}$}
\BinaryInfC{$x_3{:} A_1,\ldots,x_n{:} A_n\Rightarrow B\ \strut^{\mathbf{C}!x_2\mathbf{C}!x_1t}$}
 \dotsdDeduce
 \Deduce$x_n{:} A_n\Rightarrow\fCenter B\ \strut^{\mathbf{C}!x_{n-1}\ldots \mathbf{C}!x_1t}$
 \BinaryInfC{$\Rightarrow B\ \strut^{\mathbf{C}!x_{n}\ldots \mathbf{C}!x_1t}$}
 \UnaryInfC{$\Rightarrow\mathbf{C}!x_{n}\ldots \mathbf{C}!x_1 t{:} B\ \strut^{!\mathbf{C}!x_{n}\ldots\mathbf{C}!x_1t}$}
\DisplayProof}\\[4pt]
and\\[4pt]
{\scriptsize
\AxiomC{$\Ra A_n\ \strut^{x_n}$}
\UnaryInfC{$\Ra x_n{:}A_n\ \strut^{!x_n}$}
\AxiomC{$\Ra A_2\ \strut^{x_2}$}
\UnaryInfC{$\Ra x_2{:}A\ \strut^{!x_2}$}
\AxiomC{$\Ra A_1\ \strut^{x_1}$}
\UnaryInfC{$\Ra x_1{:}A_1\ \strut^{!x_1}$}
\AxiomC{$x_1{:} A_1,\ldots,x_n{:} A_n\Rightarrow B\ \strut^{t}$}
\UnaryInfC{$x_1{:} A_1,\ldots,x_n{:} A_n\Rightarrow  \operatorname{App}(!\overrightharp{x}, t){:} B\ \strut^{!t}$}
\BinaryInfC{$x_2{:} A_1,\ldots,x_n{:} A_n\Rightarrow  \operatorname{App}(!\overrightharp{x}, t){:} B\ \strut^{\mathbf{C}!x_1!t}$}
\BinaryInfC{$x_3{:} A_1,\ldots,x_n{:} A_n\Rightarrow  \operatorname{App}(!\overrightharp{x}, t){:} B\ \strut^{\mathbf{C}!x_2\mathbf{C}!x_1!t}$}
 \dotsdDeduce \Deduce$x_n{:} A_n\Rightarrow\fCenter\operatorname{App}(!\overrightharp{x}, t){:} B\ \strut^{\mathbf{C}!x_{n-1}\ldots\mathbf{C}!x_1!t}$
 \BinaryInfC{$\Rightarrow\fCenter\operatorname{App}(!\overrightharp{x}, t){:} B\ \strut^{\mathbf{C}!x_{n}\ldots\mathbf{C}!x_1!t}$}
\DisplayProof}\\[4pt]
 Thus, an \logic{LGP} theorem expresses the logical relations  governing  the construction of \logic{LGP} proofs. For example, the theorem \(  x{:}p\ra(!x\cdot!\mathbf{L}c_p){:} (!x\cdot\mathbf{L}c_p){:}p\) states that if \(x\) is a proof of \(p\), then  one can construct a proof of  \((!x\cdot\mathbf{L}c_p){:}p\) by applying cut to the proofs represented by \(!x\) and  \(!\mathbf{L}c_p\).

It should be remarked that cut elimination generally fails for \system{LGP} with cut.
Suppose a sequent  $\Gamma\Ra\Delta$ with exponent \(t\) occurs in a  \system{LGP} deduction. If we attempt to eliminate the  applications of cut within the the subdeduction of  $\Gamma\Ra\Delta$,  the term \(t\)  must be modified    accordingly. If  a \(!\)-rule is applied below  $\Gamma\Ra\Delta$ in the original deduction,   \(t\) appears as a subterm in the front term of the rule's principal formula.  Consequently, any modification of  subdeduction of $\Gamma\Ra\Delta$  forces a corresponding change to the terms in the endsequent. 
Such a result is to be expected, since an \logic{LGP} theorem  is a statement about the construction of its own proofs.

 \subsubsection*{The role of \(+\)}
The need for the term operator \(+\) is best manifest in the following:
\begin{exmp}
 \begin{small}
\[\AxiomC{$p \Ra  p\ \strut^{c_p}$}
\UnaryInfC{$p \Ra p\vee q\ \strut^{\mathbf{A}_R^0c_p}$}
\UnaryInfC{$x{:}p \Ra p\vee q\ \strut^{\mathbf{L}\mathbf{A}_R^0c_p}$}
\UnaryInfC{$x{:}p \Ra [!x\cdot a]{:}(p\vee q)\ \strut^{!a}$}
\UnaryInfC{$x{:}p \Ra [!x\cdot a+!t\cdot b]{:}(p\vee q)\ \strut^{\mathbf{D}^0!a}$}
\AxiomC{$q \Ra  q\ \strut^{c_q}$}
\UnaryInfC{$q \Ra p\vee q\ \strut^{\mathbf{A}_R^1c_q}$}
\UnaryInfC{$y{:}q \Ra p\vee q\ \strut^{\mathbf{L}\mathbf{A}_R^1c_q}$}
\UnaryInfC{$y{:}q \Ra [!y\cdot b]{:}(p\vee q)\ \strut^{!b}$}
\UnaryInfC{$y{:}q \Ra [!x\cdot a+!y\cdot b]{:}(p\vee q)\ \strut^{\mathbf{D}^1!b}$}
\def\defaultHypSeparation{\hskip .4in}
\BinaryInfC{$x{:}p\vee y{:}q \Ra [!x\cdot a+!y\cdot b]{:}(p\vee q)\ \strut^{\mathbf{A}_L\mathbf{D}_r!a\mathbf{D}_l!b}$}\DisplayProof\]
 \end{small}   
\end{exmp}
\noindent where $a=\mathbf{L}\mathbf{A}_R^0c_p$ and $b=\mathbf{L}\mathbf{A}_R^1c_q$. As the example shows, the formula \(p\vee q\)  first appears prefixed by two different front terms, \(!x\cdot a\) and \(!y\cdot b\), corresponding to the subdeductions in which it is introduced. These two terms are then combined into a sum
so that the two-upper-sequent rule  \op{A}{L}  can be applied.\footnote{This requirement to combine terms arises  because \op{A}{L}, on the sequent side,  is a context-sharing rule \cite{Troelstra2000}. Even if a context-independent \(\vee\)-left rule is adopted,  the requirement still arises when contraction is applied.} 
Such explicit deductions seem unavoidable when realizing the \logic{S4} theorem \((\Box p\vee\Box q)\rightarrow\Box (p\vee q)\) if terms are intended to represent proofs, two interpretations can be given for the sum operation. Each has its pros and cons. One is to treat a sum just like terms formed by other term operators, that is, as representing a single genuine proof. The other is to treat it as representing a collection of proofs, each represented by a summand. 

On the first interpretation, where \(s+t\) is  understood as a genuine proof, 
we can directly make sense of  composite terms formed by applying other operators to sums. For example,  \(!(s+t)\) represents the proof obtained by internalizing the proof \(s+t\). 
However, this interpretation also forces us to treat the proofs   represented by terms as multi-conclusion objects.  Indeed, in the deduction above, the role required of \(+\) is that it be governed by the \op{D}{}-rules. Suppose \(t{:}A\) and \( s{:}B\) are provable. Then \( (s+t){:}A\) and \( (s+t){:}B\)  are also provable. Thus,  the proof represented by \(s+t\) must  count both as a proof of \(A\) and as a proof of \(B\).

Treating  proofs as multi-conclusion objects is unconventional.  If terms represent  Hilbert-style proofs, we could perhaps regard \(+\) as concatenation of proof sequences, and  say that
any formula occurring in a proof sequence is proved by it. But in the case where terms represent deduction trees, it is much less clear what proof-theoretic construction \(+\) corresponds to.\footnote{In the arithmetical semantics for \logic{LP}, a sum of two terms is associated with a natural number that codes a multi-conclusion proof. \cite{Wang2017} proposes a variation of \logic{LP} in which   \(+\) is instead  interpreted as  an operator that forms collections of single-conclusion proofs.}

Alternatively, \(+\) may be understood  as an operator that forms collections of proofs: a formula is proved by such a collection if it is proved by at least one proof in the collection. The main advantage of this interpretation is that  it preserves the usual single-conclusion notion of proof. 
  Let us call the terms without \(+\) \emph{pure terms}, and finite sums  of  pure terms  (including pure terms themselves)  \emph{collective terms}. 
  Pure terms represent genuine proofs, while a collective term represents the collection  consisting of the proofs denoted by its pure-term summands. As shown in Proposition~\ref{sum}, \logic{LGP}  respects this interpretation of \(+\). 
 A difficulty with this approach is that
 the interpretation of terms like \(!(s+t)\), which are not themselves collective terms, is no longer immediate.  
 One natural proposal is to to adopt distributivity principles  (such as identifying terms like \(!(s+t)\) with \(!s+!t\)), but  this would require additional reduction or equivalence rules for \(+\).  
  An easy alternative is to restrict formulas so that only collective terms can occur in them.   

 In this paper,  we prefer the interpretation of \(+\) as forming collections of proofs, though in what follows we do not impose this syntactic restriction on the terms occurring in formulas.

\begin{proposition}\label{sum}
    If \(t\) is a collective term such that
    formula \(t{:}A\) is provable in \logic{LGP}, then there is a pure-term summand  \(s\)  of \(t\) such that \(s{:}A\) is also provable in \logic{LGP}. 
\end{proposition}
\begin{proof}
Let \(\mathcal{D}\) be a \system{LGP} deduction of \(\Rightarrow t{:}A\) with some exponent. 
There must be at least one application of \(!\) in \(\mathcal{D}\). Consider the last such application, and examine the part of the derivation below it. Ignoring exponents, this lower part consists of a sequence of sequents 
\(\Ra \Delta_1\), \ldots, \(\Ra \Delta_n\),
obtained by successive applications of structural rules and \op{D}{}-rules. The final sequent is the conclusion \(\Rightarrow t{:}A\), while \(\Rightarrow \Delta_1\) is the immediate consequence of the last application of \(!\). Thus \(\Ra\Delta_1\) must be of the form \(\Rightarrow s{:}A\) where  \(s\)  is a pure term and a summand of \(t\).
\end{proof}
\begin{corollary}
    If \((s+t){:}A\) is provable in \logic{LGP}, then either \(s{:}A\) or \(t{:}A\) is \logic{LGP}-provable. 
\end{corollary}
 
\subsubsection*{Self-reference}
In \logic{LP},  a phenomenon of self-reference has been investigated \cite{BK06,yu2010prehistoric}. Similarly,  it can also be found in \system{LGP}.  See the following example, where $a$ is  $\mathbf{J}^0_Lc$:
\begin{exmp}
  \begin{small}
\[\AxiomC{$   p\Ra  p\ \strut^{c}$}
\RightLabel{$\ \ \ \ (\star)$}
\UnaryInfC{$ p\wedge \neg (!x\cdot\mathbf{L}\mathbf{J}^0_
Lc){:} p\Ra  p\ \strut^{\mathbf{J}^0_
Lc}$}
\UnaryInfC{$x{:}( p\wedge \neg (!x\cdot\mathbf{L}a){:} p)\Ra  p\ \strut^{\mathbf{L}a}$}
\UnaryInfC{$ x{:}( p\wedge \neg (!x\cdot\mathbf{L}a){:} p)\Ra (!x\cdot\mathbf{L}a){:} p\ \strut^{!\mathbf{L}a}$}
\UnaryInfC{$\neg(!x\cdot\mathbf{L}a){:} p ,x{:}( p\wedge \neg (!x\cdot\mathbf{L}a){:} p)\Ra \ \strut^{\mathbf{N}_L!\mathbf{L}a}$}
\doubleLine
\UnaryInfC{$x{:}( p\wedge \neg (!x\cdot\mathbf{L}a){:} p), x{:}( p\wedge \neg (!x\cdot\mathbf{L}a){:} p)\Ra \ \strut^{\mathbf{L}\mathbf{J}^1_L\mathbf{N}_L!\mathbf{L}a}$}
\UnaryInfC{$x{:}( p\wedge \neg (!x\cdot\mathbf{L}a){:} p)\Ra \ \strut^{\mathbf{T}_L\mathbf{L}\mathbf{J}^1_L\mathbf{N}_L!\mathbf{L}La}$}
\UnaryInfC{$\Ra \neg x{:}( p\wedge \neg (!x\cdot\mathbf{L}a){:} p) \ \strut^{\mathbf{N}_R\mathbf{T}_L\mathbf{L}\mathbf{J}^1_L\mathbf{N}_L!\mathbf{L}a}$}\DisplayProof\]
\end{small}  
\end{exmp}

\noindent Further remarks. 
\begin{enumerate}
\item The self-reference of the deduction is most clearly seen in the application of \(\star\). 
Here, the term \(\mathbf{J}^0_Lc\) is introduced as part of the principal formula, and it is related to the exponent of the rule through the later applications of \(!\) and \op{T}{L}.      
\item In some  rules of \system{LGP}, the entire principal formula (as in weakening) or an inactive component within the principal formula (as in left conjunction) is not related to any formula. More precisely,  

\end{enumerate}
\begin{definition}\label{characteristic}
    A formula or subformula occurrence in a \system{LGP} deduction is called a \emph{characteristic formula} if it is \(A\) in \op{W}{L}, \op{W}{R}, \(\mathbf{J}^1_L\), \(\mathbf{A}^1_R\), or in an initial sequent, or \(B\)   in \(\mathbf{J}^0_L\) or \(\mathbf{A}^0_R\). Similarly,  the \emph{characteristic terms} of a rule or an initial sequent are \(s\) in \op{L}{} and \(\mathbf{D}^1\), \(u\) in \(\mathbf{D}^0\). 
\end{definition}

 \begin{enumerate}[resume*, topsep=0pt]
 \item[] According to the definition, it can be immediately seen among all the rules and the initial sequents in which a new term is introduced not as a characteristic term or a term within a characteristic formula or term is the eigen-term of the \(!\)-rule.   
\item A \system{LGP} deduction is called \emph{self-referential} if the exponent of an occurrence of an inference rule or the constant exponent of an occurrence of an initial sequent is related to a term in the characteristic formula or the characteristic term of the rule or the initial sequent. The example above illustrates such a self-referential deduction. 
\item A \system{LGP}-type system is said to be \emph{characteristic} if its proof-term operators explicitly index the characteristic formulas or terms of the corresponding rules (for instance, writing the left weakening operator as \(\mathbf{W}_{L, A}\) rather than \op{W}{L}). While indexing operators this way might seem preferable, as proof terms carry more explicit sequent-level information, it is in fact restrictive: no characteristic term in a rule could contain the rule's own exponent, making self-referential deductions impossible. Consequently, as shown in the following proposition, 
such a system cannot realize certain \logic{S4}-theorems, such as \(\neg\Box(p \wedge \neg\Box p)\), that inherently require self-referential deductions. 
\end{enumerate}

\begin{proposition}\label{self-ref}
    If \(\mathcal{D}\) is a \(\system{LGP}\) deduction of 
    \(\Rightarrow\neg s{:}(p\wedge\neg t{:}p)\) with some exponent, where  \(p\) is a sentential letter, and \(s,t\) are terms, then \(\mathcal{D}\) is self-referential.
\end{proposition}

\begin{proof}
For the lower part of \(\mathcal{D}\) in which no \(!\)-rule is applied, it can only be a sequence of sequents \(\Gamma_1\Rightarrow\Delta_1\), \ldots, \(\Gamma_n\Rightarrow\Delta_n\) in which each formula in \(\Gamma_i\) is one of \(s{:}(p\wedge\neg t{:}p), p\wedge\neg t{:}p, \neg t{:}p\), or \(p\), and each formula in \(\Delta_i\) is \(\neg s{:}(p\wedge\neg t{:}p)\), or  \(v{:}p\) for some summand \(v\) of \(t\) (including \(t\)). No sequent of the above type can be an initial sequent. 
Therefore, \(\mathcal{D}\) includes an application of \(!\). 
Suppose that \(\Gamma_1\Rightarrow\Delta_1\) is the lower sequent of the last application of the \(!\)-rule in \(\mathcal{D}\). Then  \(\Gamma_1\) consists of occurrences of  \(s{:}(p\wedge\neg t{:}p)\) and \(\Delta_1\) is the single formula \(v{:}p\), where \(v\) is the eigen-term of the application. Then the upper sequent of this rule is  \(\Gamma_1\Ra p\) with a subterm \(u\) of \(v\) as the exponent, where \(\Gamma_1\) is nonempty  since \(\Rightarrow p\) is not provable. Hence there is at least one formula  \(s{:}(p\wedge\neg t{:}p)\) in \(\Gamma_1\), and this formula is related to the subformula \(s{:}(p\wedge\neg t{:}p)\) in the endsequent. 
Consequently, the eigen-term \(v\), being a summand of  \(t\), is related to the corresponding occurrence of \(v\) within the \(t\) of  \(s{:}(p\wedge\neg t{:}p)\) in the endsequent, and also related to the occurrence of \(v\) in the \(t\) in \(\Gamma_1\). Likewise, every subterm of \(v\) in the \(t\) of \(\Gamma_1\) is related to the occurrence of that subterm at the corresponding position in   the \(t\) of the endsequent. 
Now consider the subterm \(u\) of the occurrence \(v\) in \(\Gamma_1\), and   trace it upward through the occurrences related to it until reaching the occurrence at which it was introduced. This occurrence  cannot lie in an eigen-term, for otherwise  it would be related to an exponent and hence occur as a proper subterm of itself (cf. Theorem~\ref{subterm}). Since an occurrence with no related predecessor is introduced either as part of an eigen-term or within a characteristic formula or characteristic term, this occurrence of \(u\) must be of the latter kind. Let \(w\) be the exponent of the rule occurrence (or the constant exponent of that initial sequent). Then \(w\) is a subterm of the exponent \(u\) and hence related to its occurrence within the eigen-term \(v\) and also to its corresponding occurrence in the \(u\) in \(\Gamma_1\), which sits in a characteristic formula or characteristic term of that rule. Therefore \(\mathcal{D}\) is self-referential.
\end{proof}

To conclude this section, we consider some alternative interpretations 
of the system \system{LGP}, based primarily on the usual interpretations of  a  \emph{sequent}.  As Gentzen indicated, a sequent can be interpreted as a  formula.   For a sequent 
\(\Gamma\Rightarrow\Delta\), its corresponding formula, denoted as \((\Gamma\Rightarrow\Delta)^\circ\), is 
 \((A_1\wedge \ldots \wedge A_n)\rightarrow (B_1\vee\ldots\vee B_n)\),  where \(\Gamma\) is \(A_1,\mathtightdots, A_n\) and \(\Delta\) is \( B_1,\mathtightdots, B_n\),  with conjunctions and disjunctions  associated to the left. If only the antecedent is empty, the corresponding formula is  \((B_1\vee\ldots\vee B_n)\);  if only the succedent is empty, it is \(\neg(A_1\wedge \ldots \wedge A_n)\); and if both are empty, it is \(p\wedge\neg p\) for some sentential letter \(p\).  Under this interpretation, an exponential sequent is simply a formula paired with a term, and the proofs represented by terms are composed of formulas \emph{simpliciter}. Then the cut rule can  be seen as a generalized form of modus ponens, and hence the operator \(\cdot\)  can again be understood as an application of this rule within a system that does not include the rule explicitly.   

In the literature, the sequent sign \(\Rightarrow\) is sometimes written as a turnstile, \(\vdash\), and treated as such, i.e.\ as a derivation relation.  
 Under this reading, an \logic{LGP} term operator can be further considered as representing a meta-level transformation mapping operand derivations to a new derivation. For instance, the term \(\op{I}{L}\)  corresponds to the derivation transformation used in proving the deduction theorem,  
 and \(!\) corresponds to the procedure   in the proof of the lifting lemma.

\section{Properties}\label{properties}
 \system{LGP} as a cut-free system possesses several structural properties. By a subformula of a formula \(A\),  we mean a formula used in building it up, classified by \emph{polarity} as either \emph{positive} or \emph{negative.} Formally,   
 every \logic{LGP} formula is a \emph{positive subformula} of itself. If a formula \(A\) is   \(\neg D\),  
 $B\wedge C$,
 $B\vee C$, $D\rightarrow B$, $t{:}\textup{B}$, then any positive subformula of \(B\) and \(C\) and any negative subformula of \(D\) is a \emph{positive subformula} of \(A\); if \(t\) is \(s+u\), then  $s{:}\textup{B}$ and $u{:}\textup{B}$ are also positive subformulas of \(A\).  Conversely, any negative subformula of \(B\) and \(C\), and any positive formula of \(D\), is a \emph{negative subformula} of \(A\). This definition generalizes the standard syntactic notion of a subformula; specifically, if \(t\) contains \(s\) as a summand, the formula \(s{:}B\) is counted as a positive subformula of \(t{:}B\).
 
  For a sequent \(\Gamma\Rightarrow\Delta\)  (and hence in any deduction containing it), subformula occurrences in \(\Delta\) retain their polarity, while those in \(\Gamma\) take the opposite polarity.  By a front term in a formula (sequent, or deduction), we mean the front term \(t\) of any subformula  occurrence of the form \(t{:}A\)  within it; the polarity of such a front term is defined to be the polarity of that subformula  occurrence. 
\begin{theorem}[Subformula Property] Let $\mathcal{D}$ be a \system{LGP} deduction   of an exponential sequent $\Gamma\Ra\Delta$ with some exponent. Then every formula occurring in any sequent in  $\mathcal{D}$ is a subformula of $\Gamma\Ra\Delta$, and its  polarity  in  the sequent is preserved in $\Gamma\Ra\Delta$. 
\end{theorem}
\begin{theorem}[Subterm Property I]\label{subterm} 
Let $\mathcal{D}$ be a  \system{LGP} deduction  of $\Gamma\Ra\Delta$ with exponent \(t\) and let $\Gamma'\Ra\Delta'$ be a sequent in $\mathcal{D}$ with exponent \(s\). Then \(s\) is a subterm of \(t\), and every interior term in $\Gamma'\Ra\Delta'$ is a subterm of an interior term in $\Gamma\Ra\Delta$.\\[4pt] 
Furthermore, 
\begin{enumerate}
    \item if \(u{:}A\) is a positive subformula of \(\Gamma'\Rightarrow\Delta'\), then \(u\) is a summand of the front term \(u'\) of some positive subformula \(u'{:}A\) of $\Gamma\Ra\Delta$; 
    \item If   \(u{:}A\) is a negative subformula of \(\Gamma'\Rightarrow\Delta'\), then \(u{:}A\) is a negative subformula of $\Gamma\Ra\Delta$, and \(!u\) may occur as the left operand of an application term \(!u\cdot v\) that is a subterm of a summand of the front term of some positive subformula of $\Gamma\Ra\Delta$. 
\end{enumerate}
\end{theorem}

 Following standard proof-theoretic practice, we do not formally define the notions of  \emph{occurrence} and \emph{relatedness}, as their intuitive use is sufficiently clear (as we have used this intuition in the above discussion of self-referentiality). For brevity, we will occasionally omit explicit mention of \emph{occurrence} when the context is clear. We record below several observations concerning these notions, some of which will be needed in our later discussion.  
  \\[4pt] 
    \textbf{Observations:}

\vspace*{2pt}
    
    \begin{enumerate}[nosep,leftmargin=17pt]
    \item In any \system{LGP} deduction, if we substitute a fixed term for every variable related to a given variable, the result is also a \system{LGP} deduction. 
    \item\label{independent}  It can easily be verified that no two distinct negative front terms in the endsequent of a deduction are related to each other  (and similarly for positive front terms).     
    Consequently, if   every negative front term in the endsequent is a variable, substituting a term for every variable related to a designated negative front term  leaves the remaining negative front terms unaffected. 
    \item Two term operators in a deduction are  
\emph{related} if they are  corresponding occurrences within related term occurrences.  For example, in the deduction of $\Ra x{:}p\ra(!x\cdot!\mathbf{L}c_p){:} (!x\cdot\mathbf{L}c_p){:}p\ \strut^{\mathbf{I}_R!!\mathbf{L}c_p}$ in Example~\ref{4axiom}, both occurrences of \(\mathbf{L}c_p\) in the sequent are related to the occurrence of \(\mathbf{L}c_p\) in the exponent; consequently, the two occurrences of \(\mathbf{L}\) in the sequent  are related to each other, and to the \(\mathbf{L}\) in the exponent. 
 \item An \emph{atom} is a constant, a variable, or a proof-term operator.  It is easy to see that in a deduction each exponent is related uniquely to a distinct subterm in the deduction's exponent. There is indeed a one-to-one correspondence between the deduction nodes and the atoms in its exponent.  
 Specifically, each constant exponent  of an initial sequent, each variable exponent  of an assumption, and each  proof-term operator of an inference rule is related to a distinct 
 atom
 in the exponent of the deduction. 
 Hence if two proof-term operators in the deduction's exponent are related to each other, then   the  term operators of those inference rules are related to each other. 
 \item Two distinct term operators in the deduction's exponent  are related to each other only if 1) each is related to a term operator  in an eigen-term; 2) these eigen-terms occur in formulas that are related to each other in the deduction. Here is an example:
  \end{enumerate}
  \begin{exmp}\label{E:folded}
\[\AxiomC{\(p{\Rightarrow}p\, \strut^{c}\)}
    \UnaryInfC{\(x{:}p{\Rightarrow}p\, \strut^{\op{L}{}c}\)}
    \UnaryInfC{\(x{:}p{\Rightarrow} (!x{\cdot}\op{L}{}c){:}p\, \strut^{!\op{L}{}c}\)}\RightLabel{\(({\star})\)}
    \UnaryInfC{\(x{:}p{\Rightarrow} (!x{\cdot}!\op{L}{}c){:}s{:}p\, \strut^{!!\op{L}{}c}\)}
            \AxiomC{\(p{\Rightarrow}p\, \strut^{c}\)}
            \UnaryInfC{\(x{:}p{\Rightarrow}p\, \strut^{\op{L}{}c}\)}
            \UnaryInfC{\(x{:}p{\Rightarrow} (!x{\cdot}\op{L}{}c){:}p\, \strut^{!\op{L}{}c}\)}\RightLabel{\(({\star}{\star})\)}
            \UnaryInfC{\(x{:}p{\Rightarrow} (!x{\cdot}!\op{L}{}c){:}s{:}p\, \strut^{!!\op{L}{}c}\)}\RightLabel{\(({\star}{\star}{\star})\)}
    \BinaryInfC{\((x{:}p\vee x{:}p){\Rightarrow} (!x{\cdot}!\op{L}{}c){:}s{:}p\, \strut^{\op{A}{L}!!\op{L}{}c!!\op{L}{}c}\)}\DisplayProof\]where \(s= !x{\cdot}\op{L}{}c\). 
  \end{exmp}
 \begin{enumerate}[resume*, topsep=0pt]
 \item[]  Both the second and the fourth \(!\) in the exponent of the endsequent are related to the \(!\)-operator on  \(\mathbf{L}c\) in the endsequent due to the rules \((\star), (\star\star)\), and \((\star\star\star)\); hence they are related to each other.
\item A \system{LGP} deduction is \emph{injective} if every leaf sequent is associated with a distinct exponent. Consequently, in an injective deduction, all exponents occurring in the deduction are distinct (the example above is non-injective). Furthermore, all subterms within these exponents are distinct; in particular, all constants and variables, if any, are distinct. Even if two occurrences of term operators in the deduction’s exponent are syntactically identical, they are not related to each other.  
\item If no two term operators of distinct inference rules in a deduction are related to each other, substituting a term operator, or a sequence of term operators, for the operator of a given rule and all operators related to it leaves all other rules in the deduction unaffected. 
\end{enumerate}

\vspace*{6pt}

\begin{theorem}[Subterm Property II]\label{close_terms}
Let \(\mathcal{D}\) be a deduction of \(\Gamma\Ra\Delta\) with exponent \(t\). 
\begin{enumerate}
    \item If \(\mathcal{D}\) is assumption-free, then \(t\) is closed, and contains neither \(+\) nor \(\cdot\).  
    \item If \(t\) contains variables, \(+\), or \(\cdot\), then \(\mathcal{D}\) has  assumptions and every variable, \(+\) and \(\cdot\) occurring  in \(t\) originates from the exponents of some assumptions. In particular, if  all assumptions in  \(\mathcal{D}\) have only variables as exponents, then the variables in \(t\) are  precisely the exponents of the assumptions. 
    \item If \(t\) contains none of  \(!\), \op{L}{}, \(\mathbf{D}^0\), and \(\mathbf{D}^1\), then  all inference rules applied in  \(\mathcal{D}\) are sentential rules (including structural rules).    
\end{enumerate}
\end{theorem}
\begin{definition}\label{unfolded}
    A \system{LGP} deduction is called \emph{unfolded} if no proof-term operators of distinct inference rules are related; otherwise it is called \emph{folded}. 
\end{definition} 
Example~\ref{E:folded} is a folded deduction.
\begin{lemma}\label{L:unfolded}
     Let \(\mathcal{D}\) be a \system{LGP} deduction. The following are equivalent:
    \begin{enumerate}
        \item \(\mathcal{D}\) is unfolded;
        \item no two eigen-terms in \(\mathcal{D}\) are  related;
        \item no two distinct occurrences of proof-term operators in the exponent of  \(\mathcal{D}\) are related. 
    \end{enumerate}
\end{lemma}

  The \emph{height} of a deduction is the number of sequents along its
longest branch. The results above are established by straightforward induction on the height of \(\mathcal{D}\); in each case, the claim follows by direct inspection of the initial sequents and inference rules of \system{LGP}. 

\subsubsection*{Derived rules and derived term operators}
Every derivation in \system{LGP} of a derived rule determines a derived proof-term operator, obtained by composing the  term operators of the rules used in that derivation.  Conversely, every composable sequence of proof-term operators corresponds to a derived rule. Since  \logic{LGP} terms are written in Polish notation, given  
operators \op{X}{1}, \ldots, \op{X}{m} of arities \(n_1\), \ldots, \(n_m\), the composite   \op{X}{1}\ldots\op{X}{m} has arity \(\sum_{i=1}^{m} (n_i - 1) + 1\). In particular, a sequence of unary operators is again unary. For example, \op{R}{L}\op{E}{L} is associated with the rule where the second formula in the upper antecedent rotates to the last in the lower antecedent. For a term operator \op{X}{}, primitive or derived, \((\op{X}{})^n\) denotes \(n\) consecutive copies of \op{X}{}, and \((\op{X}{})^0\) is the empty sequence. In the following, we consider several derived term operators and their corresponding rules.   
    
\begin{lemma}\label{Outerterm}
Let $\Gamma_1$, $\Gamma_2$, $\Delta$ be sequences of formulas with $\lvert\Gamma_1\rvert=n$, $\lvert\Gamma_2\rvert=m$.   
 The following rule is derivable in $\operatorname{\mathcal{G}\mathsf{LGP}}$:
\begin{prooftree}
\AxiomC{$ A ,\Gamma_1, B ,\Gamma_2\Ra \Delta\ \strut^t$}
\UnaryInfC{$ B ,\Gamma_1, A ,\Gamma_2\Ra \Delta\ \strut^{(\mathbf{R}_L\mathbf{E}_L)^{(m+1)}\mathbf{E}_L(\mathbf{R}_L\mathbf{E}_L)^nt}$} 
\end{prooftree}
Symmetrically, the analogous rule for the succedent is obtained  by interchanging $L$ and $R$. 
\end{lemma}
\begin{proof}
Here is the deduction: 
\begin{prooftree}
\AxiomC{$ A ,\Gamma_1, B ,\Gamma_2\Ra \Delta\ \strut^t$}
\doubleLine
\UnaryInfC{$ A , B ,\Gamma_2,\Gamma_1\Ra \Delta\ \strut^{(\mathbf{R}_L\mathbf{E}_L)^nt}$}
\UnaryInfC{$ B , A ,\Gamma_2,\Gamma_1\Ra \Delta\ \strut^{\mathbf{E}_L(\mathbf{R}_L\mathbf{E}_L)^nt}$}
\doubleLine
\UnaryInfC{$ B ,\Gamma_1, A ,\Gamma_2\Ra \Delta\ \strut^{(\mathbf{R}_L\mathbf{E}_L)^{(m+1)}\mathbf{E}_L(\mathbf{R}_L\mathbf{E}_L)^nt}$}
\end{prooftree}\end{proof}

Let $\g{E}{L}(n, m)$ denote the compound $(\mathbf{R}_L\mathbf{E}_L)^{(m+1)}\mathbf{E}_L(\mathbf{R}_L\mathbf{E}_L)^n$, and $\mathbf{S}_L(n,m,l)=\g{E}{L}(n{-}1,m{+}1{+}l)\g{E}{L}(n{+}m,l)\g{E}{L}(n{-}1,m{+}1{+}l)$ for \(0{<}n\) and $\mathbf{S}_L(0,m,l)=\g{E}{L}(m, l)$. We have the following:
\begin{prooftree}
\AxiomC{$\Gamma_1, A ,\Gamma_2, B ,\Gamma_3\Ra \Delta\ \strut^t$}
\UnaryInfC{$\Gamma_1, B ,\Gamma_2, A ,\Gamma_3\Ra \Delta\ \strut^{\mathbf{S}_L(n,m,l)t}$}
\end{prooftree}
where $\lvert\Gamma_1\rvert$, $\lvert\Gamma_2\rvert$, and $\lvert\Gamma_3\rvert$ are $n$, $m$, and $l$, respectively. $\mathbf{S}_R$ is defined in a similar way, with the positions in the succedent counted from the right.  Then 
 operators for permutation can be obtained: 
\begin{lemma}\label{permutation}
For any \(n,m\geq 0\) and any permutations $p$ on $\{1,\ldots,n\}$ and \(q\) on $\{1,\ldots,m\}$, there are derived operators $\mathbf{P}_{L(p)}$ and $\mathbf{P}_{R(q)}$ such that
\begin{prooftree}
\AxiomC{$A_1,\ldots,A_n\Ra B_1,\ldots,B_m\, \strut^t$}
\UnaryInfC{$A_{p(1)},\ldots,A_{p(n)}\Ra  B_1,\ldots,B_m\, \strut^{\mathbf{P}_{L(p)}t}$} 
\end{prooftree}
and 
\begin{prooftree}
\AxiomC{$A_1,\ldots, A_n\Ra  B_1,\ldots, B_m\ \strut^t$}
\UnaryInfC{$ A _{1},\ldots, A_{n}\Ra  B_{q(1)},\ldots, B_{q(m)}\ \strut^{\mathbf{P}_{R(q)}t}$} 
\end{prooftree}
\end{lemma}
\begin{proof}
If \(p(1)\neq 1\), we first obtain the following deduction 
\[\AxiomC{$A_1,\ldots,A_n\Ra B_1,\ldots,B_m\, \strut^t$}
\UnaryInfC{$A_{p(1)}, A_2\ldots,A_{p(1)-1},A_1,A_{p(1){+}1},\ldots, A_n\Ra  B_1,\ldots,B_m\, \strut^{\mathbf{S}_L(0,k,l)t}$}\DisplayProof\]
where \(k=p(1){-}2\) and  \(l=n{-}p(1)\).
Suppose $A_{p(1)},\ldots,A_{p(i-1)}$ already occupy positions $1,\ldots,i-1$, and let $j$
be the current position of $A_{p(i)}$, so $i\leq j\leq n$. If $j=i$, proceed to $i+1$; otherwise apply $S_L(i{-}1,j{-}i{-}1,n{-}j)$, which exchanges positions $i$ and $j$ while fixing positions $1,\ldots,i-1$. After at most $n-1$ steps the antecedent is $A_{p(1)},\ldots,A_{p(n)}$; let $\mathbf{P}_{L(p)}$ be the composite of the operators  \(\mathbf{S}_L\) applied above. $\mathbf{P}_{R(q)}$ can be obtained similarly for the succedent by using \(\mathbf{S}_R\).  
\end{proof} 

Let \(p\) be the permutation on \(\{1,\ldots, n{+}m\}\) such that \(p(i){=}i{+}1\) if \(i{<}n\),  \(p(n){=}1\), and \(p(i){=}i\) if \(n{<}i\). Define \(\g{R}{L}(n,m)=\mathbf{P}_{L(p)}\). We have ($\lvert\Gamma\rvert=m$): 
\begin{prooftree}
\AxiomC{$ A _1, A _2,\ldots,  A _n,\Gamma\Ra\Delta\ \strut^{t}$}
\UnaryInfC{$ A _2,\ldots,  A _n, A _1,\Gamma\Ra\Delta\ \strut^{\g{R}{L}(n,m)t}$}
\end{prooftree} 
Let \(\g{E}{L}(k,l,m)=(\g{R}{L}(k{+l,m}))^k\), which transforms an antecedent \(\Gamma_1, \Gamma_2,\Gamma_3\), with $\lvert\Gamma_1\rvert=k, \lvert\Gamma_2\rvert=l, \lvert\Gamma_3\rvert=m$ into  \(\Gamma_2, \Gamma_1,\Gamma_3\).  
\begin{lemma}
    For \(0<k\) and $\lvert\Gamma_1\rvert=n, \lvert\Gamma_2\rvert=m$, there is a term operator $\g{T}{L}(k,n,m)$ such that 
    \begin{prooftree}
\AxiomC{$A_1,\ldots, A_k, \Gamma_1,  A_1,\ldots, A_k, \Gamma_2\Ra\Delta\ \strut^{t}$}
\UnaryInfC{$A_1,\ldots, A_k, \Gamma_1, \Gamma_2\Ra\Delta\strut^{\g{T}{L}(k,n,m)t}$}
\end{prooftree}     
\end{lemma}
\begin{proof}
It is by induction on \(k\). For \(k{=}1\), let $\g{T}{L}(1, n,m)=\op{T}{L}(\g{R}{L}(n{+}2,m))^{n{+}1}$:
    \begin{prooftree}
\AxiomC{$A, \Gamma_1,  A, \Gamma_2\Ra\Delta\ \strut^{t}$}
\UnaryInfC{$A, A, \Gamma_1,\Gamma_2\Ra\Delta\strut^{(\g{R}{L}(n{+}2,m))^{n{+}1}t}$}
\UnaryInfC{$ A, \Gamma_1,\Gamma_2\Ra\Delta\strut^{\op{T}{L}(\g{R}{L}(n{+}2,m))^{n{+}1}t}$}
\end{prooftree}
Suppose that \(\g{T}{L}(k{-}1,n,m)\) for any \(n,m\) have been defined, let  
\[\g{T}{L}(k,n,m){=}(\op{R}{L})^{n+m+1}\g{T}{L}(1,n,m{+}k{-}1)(\op{R}{L})^{k{-}1}\g{T}{L}(k{-}1, n{+}1,m{+}1)\]
Then 
\begin{prooftree}
\AxiomC{$A_1,\ldots, A_k, \Gamma_1,  A_1,\ldots, A_k, \Gamma_2\Ra\Delta\ \strut^{t}$}
\UnaryInfC{$A_1, \ldots, A_k, \Gamma_1, A_k, \Gamma_2\Ra\Delta\strut^{\g{T}{L}(k{-}1, n{+}1,m{+}1)t}$}
\UnaryInfC{$ A_k, \Gamma_1, A_k, \Gamma_2, A_1, \ldots, A_{k{-}1}\Ra\Delta\strut^{(\op{R}{L})^{k{-}1}\g{T}{L}(k{-}1, n{+}1,m{+}1)t}$}
\doubleLine
\UnaryInfC{$ A_1, \ldots, A_k, \Gamma_1,  \Gamma_2\Ra\Delta\strut^{\g{T}{L}(k, n,m)t}$}
\end{prooftree} 
\end{proof}

\noindent Let \(\g{I}{L}(n,m,k)=(\op{R}{L})^{m{+}k}\g{E}{L}(k,m,{n{+}1})\g{T}{L}(k,m,n{+}1)(\op{R}{L})^{n+1}\op{I}{L}\).  Then \(\g{I}{L}(n,m,k)\) acts as follow, where $\lvert\Gamma\rvert=n$ and  $\lvert\Pi\rvert=m$: 
{\small
\begin{prooftree}
    \AxiomC{$\Gamma, C_1,\ldots, C_k \Ra\Delta, A\ \strut^{s}$}  \AxiomC{$B, \Pi, C_1,\ldots, C_k\Ra\Sigma\ \strut^{t}$}
 \BinaryInfC{$A\ra B,\Gamma, C_1,\ldots, C_k, \Pi, C_1,\ldots,C_k\Ra\Delta, \Sigma\ \strut^{\mathbf{I}_Lst}$}
\UnaryInfC{$ C_1,\ldots, C_k, \Pi, C_1,\ldots,C_k, A\ra B,\Gamma\Ra\Delta, \Sigma\ \strut^{(\op{R}{L})^{n+1}\mathbf{I}_Lst}$}
\UnaryInfC{$ C_1,\ldots, C_k, \Pi, A\ra B,\Gamma\Ra\Delta, \Sigma\ \strut^{\g{T}{L}(k,m,n{+}1)(\op{R}{L})^{n+1}\op{I}{L}st}$}
\UnaryInfC{$ \Pi, C_1,\ldots, C_k,  A\ra B,\Gamma\Ra\Delta, \Sigma\ \strut^{\g{E}{L}(k,m,{n{+}1})a}$}
\UnaryInfC{$A\ra B,\Gamma,\Pi, C_1,\ldots,C_k\Ra\Delta, \Sigma\ \strut^{(\op{R}{L})^{m{+}k}\g{E}{L}(k,m,{n{+}1})a}$}
\end{prooftree}
with \(a=\g{T}{L}(k,m,n{+}1)(\op{R}{L})^{n+1}\op{I}{L}st\).}

\subsubsection*{Results with sentential deductions only}
Disregarding the exponents, \system{LGP} is an extension of classical sentential sequent calculus. Here are some classical derivability results in the setting of \system{LGP}  we shall need.  
A p-set is a pair of sets of formulas.  A p-set \((S,T)\) is the range of a sequent \(\Gamma\Rightarrow\Delta\) if \(S\) is the set of formulas in \(\Gamma\) and \(T\) is the set of formulas in  \(\Delta\). 
\begin{lemma}
    If sequents \(\Gamma\Rightarrow\Delta\) and \(\Gamma'\Rightarrow\Delta'\) have the same range,  \(\Gamma\Rightarrow\Delta\vdash_\logic{LGP} \Gamma'\Rightarrow\Delta'\).  
\end{lemma}
\begin{proof}
     A \system{LGP} deduction of \(\Gamma'\Rightarrow\Delta'\) from \(\Gamma\Rightarrow\Delta\) can be constructed by applying structural rules only. 
\end{proof}

\begin{definition}
Let \((S,T)\) be a p-set. An \emph{immediate reduct} of \((S,T)\) is any p-set 
obtained  according to one of the following rules: 
\begin{itemize}
    \item if \(A\in S\) is removed: add \(B\) to \(T\) if \(A\) is \(\neg B\);  add  both \(B\) and \(C\) to \(S\) if \(A\) is \(B\wedge C\); add either \(B\) or \(C\) to \(S\) if \(A\) is \(B\vee C\); add \(B\) to \(T\) or \(C\) to \(S\) if \(A\) is \(B\rightarrow C\); 
    \item  if \(A\in T\) is removed:   add \(B\) to \(S\) if \(A\) is \(\neg B\); add either \(B\) or \(C\) to \(T\) if \(A\) is \(B\wedge C\);  add both \(B\) and \(C\) to \(T\) if \(A\) is \(B\vee C\);  add \(B\) to \(S\) and \(C\) to \(T\) if \(A\) is \(B\rightarrow C\). 
\end{itemize}
\end{definition}
 
A p-set \((S',T')\) is a \emph{reduct} of a p-set \((S,T)\) if \((S',T')\) is obtained from \((S,T)\) by applying zero or more immediate reduct steps. A p-set without any immediate reduct is called \emph{fundamental}. 
   
\begin{lemma}\label{finite_fundamental} 
\begin{enumerate}
    \item  Every fundamental p-set is composed of sentential letters and formulas of the form \(t{:}A\). 
    \item Every finite p-set  (both sets finite) has finitely many fundamental reducts; consequently, the range of a sequent has at most finitely many fundamental reducts. 
\end{enumerate}
 \end{lemma} 

The reduct and immediate reduct relation are also extended to sequents such that a sequent \(\Pi\Rightarrow \Sigma\) is a (an immediate) reduct of a sequent \(\Gamma\Rightarrow\Delta\) if the range of  \(\Pi\Rightarrow \Sigma\) is a (an immediate) reduct of the range of \(\Gamma\Rightarrow\Delta\).  
\begin{lemma}\label{reducts}
If \(\Pi\Rightarrow\Sigma\) is a reduct of \(\Gamma\Rightarrow\Delta\), and  \(\vdash_\logic{LGP}\Gamma\Rightarrow\Delta\), then \(\vdash_\logic{LGP}\Pi\Rightarrow\Sigma\).
\end{lemma}

\begin{proof}
Let the \emph{proper-height} of a branch of a deduction refer to the number of sequents which are not the lower sequents of  structural rules. The \emph{proper-height} of a deduction is the largest proper-height of its branches. It is sufficient to prove the case that \(\Pi\Rightarrow\Sigma\) is an immediate reduct of \(\Gamma\Rightarrow\Delta\). 
We prove this by induction on the proper-height of a \system{LGP}-deduction of \(\Gamma\Rightarrow\Delta\) with some exponent. Suppose the deduction of \(\Gamma\Rightarrow\Delta\) (omitting exponents) is the sequence: \(A\Rightarrow A, \ldots, \Gamma\Rightarrow\Delta\), where only structural rules are applied, 
and suppose \(A\) is of the form \(B\vee C\). Then for \(\Pi\Rightarrow \Sigma\), there are the following three cases: 1) \(A\) is in both \(\Pi\) and \(\Sigma\); 2) \(A\) in \(\Sigma\), and either \(B\) or \(C\) in \(\Pi\), and  3) \(A\) in \(\Pi\)  and \(B, C\) in \(\Sigma\). In each of these cases,  \(\Pi\Rightarrow\Sigma\) is derivable. For \(A\) to be a formula of other forms, the discussion is similar.   

Now suppose that \(A\) is of the form \(B\vee C\), and the lower part of a deduction of  \(\Gamma\Rightarrow\Delta\) is the following: 
\begin{prooftree}
    \AxiomC{\(B, \Gamma'\Rightarrow\Delta'\)}
    \AxiomC{\(C, \Gamma'\Rightarrow\Delta'\)}
    \BinaryInfC{\(A, \Gamma'\Rightarrow\Delta'\)}
    \doubleLine
    \RightLabel{structural rules}
    \UnaryInfC{\(\Gamma\Rightarrow\Delta\)}
\end{prooftree}
For the immediate reduct  \(\Pi\Rightarrow\Sigma\), if \(A\) is in \(\Pi\), let \(\Pi'\) be the sequence obtained by having all the \(A\)'s in \(\Pi\) removed. Then the induction hypothesis applies to both premises: if \(A\) is not in \(\Gamma'\),   the immediate reduct \(B, \Pi'\Rightarrow\Sigma\) of \(B, \Gamma'\Rightarrow\Delta'\) and the immediate reduct \(C, \Pi'\Rightarrow\Sigma\) of \(C, \Gamma'\Rightarrow\Delta'\) are provable; if \(A\) is in \(\Gamma'\),    the immediate reduct  \(B, A, \Pi'\Rightarrow\Sigma\) of \(B, \Gamma'\Rightarrow\Delta'\) and the immediate reduct \(C, A, \Pi'\Rightarrow\Sigma\) of \(C, \Gamma'\Rightarrow\Delta'\) are provable. In both cases,  \(A, \Pi'\Rightarrow\Sigma\) is provable, so is \(\Pi\Rightarrow\Sigma\). 

If \(A\) is not in \(\Pi\), then either \(B\) or \(C\) is in \(\Pi\). Let \(B\) be in \(\Pi\), and \(\Pi'\)  the sequence with all \(B\)'s removed from \(\Pi\). Then \(B, \Pi'\Rightarrow\Sigma\)   either has the same range as \(B, \Gamma'\Rightarrow\Delta'\)  
or  (when \(A\) is in \(\Gamma'\)) is an immediate reduct of \(B, \Gamma'\Rightarrow\Delta'\) . In either case, \(\Pi\Rightarrow\Sigma\) is provable. It is similar for \(C\) in \(\Pi\). For \(A\) to be a formula of other forms or to be in \(\Delta\), the discussion is similar. 
\end{proof}
\begin{lemma}\label{deduction}
    Let \((U_1, V_1)\),\ldots,  \((U_n, V_n\)) be all the fundamental reducts of \((S, T)\), and suppose \((U_1, V_1)\),\ldots,  \((U_n, V_n\)), \((S, T)\) are the ranges of sequents \(\Pi_1\Rightarrow\Sigma_1\), \ldots, \(\Pi_n\Rightarrow\Sigma_n\), \(\Gamma\Rightarrow\Delta\) respectively. Then
    \begin{enumerate}
        \item  \(\Pi_1\Rightarrow\Sigma_1,  \ldots,  \Pi_n\Rightarrow\Sigma_n\vdash_\logic{LGP}\Gamma\Rightarrow\Delta\)
        \item if \(\vdash_\logic{LGP}\Gamma\Rightarrow\Delta\), then \(\vdash_\logic{LGP}\Pi_i\Rightarrow\Sigma_i\), for any \(1\leq i\leq n\).  
    \end{enumerate}
\end{lemma}
\begin{proof}
    For 1), it straightforward to construct a deduction of  \(\Gamma\Rightarrow\Delta\) from  \(\Pi_1\Rightarrow\Sigma_1\), \ldots, \(\Pi_n\Rightarrow\Sigma_n\) by applying sentential connective and structural rules only. 2) is a corollary of Lemma~\ref{reducts}.  
\end{proof}

\subsubsection*{Decidability}
\begin{theorem}
For any  sequent \(\Gamma\Rightarrow\Delta\) and term \(t\), it is decidable whether there is a deduction of \(\Gamma\Rightarrow\Delta\, \strut^t\).
\end{theorem}
This is trivial, since all the needed information to construct the deduction is stored in the exponent. However, for the provability of a sequent, we can also provide an algorithm as follows. The procedure starts with the range \((S, T)\) of the target sequent and constructs a tree whose nodes are p-sets. \\[6pt] 
\textbf{Stage 1.} For every non-fundamental leaf, including the initial p-set \((S, T\)), attach all of its fundamental reducts  as successors. \\[4pt] 
\textbf{Stage 2.} For every unmarked fundamental leaf \((U, V)\), mark \((U, V)\) as \emph{ finished} if it satisfies one of the following conditions:

1.   \(U\cap V\) is not empty; 

2. there are a formula \(t{:}B \in V\),  a term \(s\), and a finite, possibly empty, sequence of formulas \(t_1{:}A_1\), \ldots, \(t_n{:}A_n\) whose elements all belong to \(U\),  such that there is a \system{LGP} deduction of \(t_1{:}A_1, \ldots, t_n{:}A_n\Rightarrow B\) with exponent \(s\) and $(!t_n\cdot(!t_{n-1}\cdot(\cdots(!t_1\cdot s))\cdots)$ is a summand of \(t\). \\[4pt] 
\textbf{Stage 3.} After stage 2, proceed as follows.

1. If every leaf is marked, return \textbf{true} and stop.

2. If there is an unmarked  fundamental leaf \((U,V)\) such that \(U\) contains  no formula of the form \(t{:}A\), return \textbf{false} and stop. 

3. For each unmarked fundamental leaf \((U,V)\), let \(U^\sharp=\{A | t{:}A\in U \) for some \(t\) and \(A\not\in U'\) for every  \((U', V')\) on the branch ending at   \((U,V) \}\). If \(U^\sharp\) is empty, return \textbf{false} and stop. 

4. Otherwise  for each unmarked fundamental leaf  \((U,V)\),  attach \((U\cup U^\sharp, V)\)  as a successor of  \((U,V)\), and repeat the procedure from Stage 1.    

\begin{theorem}
For any sequent \(\Gamma \Rightarrow \Delta\) of \(\logic{LGP}\)-formulas,
whether \(\Gamma \Rightarrow \Delta\) is \logic{LGP}-provable is decidable.
\end{theorem}
\begin{proof}
Run the above algorithm on the range \((S,T)\) of the sequent
\(\Gamma \Rightarrow \Delta\). The algorithm terminates: the tree it creates is finite, and the stopping conditions exhaust all possible cases.
The tree is finite because only finitely many distinct p-sets can be generated from the finite p-set \((S,T)\), every node has finitely many successors, and no p-set recurs along a branch. The last holds because the successors added at Stage 1 have strictly lower complexity and each application of Stage 3(4) adds the nonempty \(U^\sharp\).  

The tree of p-sets created by the algorithm provides a  guide for constructing a deduction of \(\Gamma \Rightarrow \Delta\) from the bottom up. 
Each node of the tree may be regarded as the range
of a corresponding sequent.  If a node is extended at Stage 1, then, by
Lemma~\ref{deduction}(1), the sequent corresponding to that node is
deducible from the sequents corresponding to its successor nodes. If a
node is extended at Stage 3(4), then the corresponding deduction can be
constructed mainly by applications of the \(\mathbf{L}\)-rule.
Leaves finished at Stage 2(1), up to structural
rules, are ranges of initial sequents, while leaves finished at Stage 2(2) are ranges
of provable sequents whose deductions are determined by the given proof terms. Therefore, if the algorithm returns \textbf{true},  \(\Gamma \Rightarrow \Delta\) is provable. 

Conversely, if some successor of a node cannot be the range of a provable sequent,
then neither can the node itself. In particular, when a node is
extended at Stage 1, this follows from Lemma~\ref{deduction}(2). If the
algorithm stops at Stage 3(2), then there is a leaf which can only be the
range of a sequent that is neither an initial sequent nor the lower sequent of any
rule.  If the algorithm stops at Stage 3(3), then there is a leaf whose
corresponding sequent can only be obtained from a sequent corresponding to
one of its ancestors, and hence any attempted deduction would form a
cycle. Since deductions are finite, such a cyclic dependency cannot occur
in a deduction. Therefore, if the algorithm returns \textbf{false},  \(\Gamma \Rightarrow \Delta\) is not provable.  
\end{proof}
 
\section{Internalization}
The Internalization Property is the ability of a system to encode its own provability. 
In \logic{LGP}, if a formula \(A\) is provable, there is a term \(t\) such that \(\Rightarrow A\) with the term \(t\) as the exponent has a \system{LGP} deduction. By design, \(t\) record the structure of the deduction of \({\Rightarrow}A\), and by an application of the \(!\)-rule,  $\Rightarrow t{:}A$ is derived which expresses exactly that \(t\) is a proof of \(A\).  
Certainly, the \(!\)-rule does more than this. As we have mentioned, it could be understood as the lifting lemma built into the system.

With the machinery of \logic{LGP} and \system{LGP}, a stronger result can be obtained.   
We will show that the deduction on the left below can be transformed into a deduction on the right 
 \begin{center}
\AxiomC{${\Ra}A_1\ \strut^{x_1}\ \ \cdots\ \ {\Ra}A_n\ \strut^{x_n}$}
\branchDeduce 
\Deduce$\Ra \fCenter B\ \strut^t$
\DisplayProof\ \ \ \ \ $\rightsquigarrow$\ \ \ \ \AxiomC{}
\branchDeduce 
\Deduce$x_1{:}A^*_1,\ldots,\fCenter  x_n{:}A^*_n \Ra B^*\ \strut^{t^*}$
\DisplayProof
\end{center} 
where \(*\) is a translation on terms, extended to formulas. That this transformation is possible relies on the nature of sequent calculus, in which the antecedent of a sequent provides room  for accumulating formulas as local assumptions,  an interpretation  that matches the reading of the sequent sign as a turnstile. The transformation  amounts to an internalization at the level of sequents where the global assumptions, \(\Rightarrow A_1,\ldots,\Rightarrow A_n\),
are absorbed into the antecedent of the endsequent  to yield a theorem. We show that such a transformation gives rise to a translation \(*\) that  carries the open exponent \(t\) of the left deduction to a closed term \(t^*\) on the right.  

We prove the result in full generality.  
For arbitrary sequent assumptions \(\Gamma\Rightarrow\Delta\), the corresponding formulas \((\Gamma\Rightarrow\Delta)^\circ\) can be added to the antecedent of the endsequent to form a provable exponential sequent.

\vspace*{6pt}

Two \logic{LGP} formulas are \emph{term-variants} if they differ only in terms, with all sentential  letters and connective structure unchanged. A map \((\cdot)^*\) on formulas is \emph{term-modifying}  if for any formula \(A\), \(A^*\) and \(A\) are term-variant.  We extend \((\cdot)^*\) to sequences of formulas by \((A_1,\ldots, A_n)^*=A_1^*,\ldots, A^*_n\), to sequents by \((\Gamma\Rightarrow\Delta)^*\) being \(\Gamma^*\Rightarrow\Delta^*\).  In general, term variants of provable sequents need not be provable in  \logic{LGP}. However, as can be checked by induction on the height of a deduction, this property does hold for sequents proved using only sentential rules.

\begin{lemma}\label{term-modifying}
Let \((\cdot)^*\) be a term-modifying map. Suppose there is a deduction  of \(\Gamma{\Rightarrow}\Delta\) with exponent \(t\)  from the sequents \(\Gamma_1\Rightarrow\Delta_1,\ldots,\Gamma_n\Rightarrow\Delta_n\) with variable exponents \(x_1,\ldots,x_n\), respectively, and no occurrences of \(!\), \(\op{L}{}\), \(\op{D}{}^0\), and  \(\op{D}{}^1\) are in  \(t\). Then there is a deduction of \(\Gamma^*{\Rightarrow}\Delta^*\) \emph{with exponent} \(t\) \emph{from the sequents} \(\Gamma_1^*\Rightarrow\Delta_1^*,\ldots,\Gamma^*_n\Rightarrow\Delta^*_n\) \emph{with exponents} \(x_1,\ldots,x_n\). 
\end{lemma}

With the definition of   \((\Gamma\Rightarrow\Delta)^\circ\), we have the following:   
\begin{lemma}\label{local-premise}
Let $\Gamma\Ra\Delta$ be a sequent and let $\Lambda$ be any finite sequence of formulas containing  $(\Gamma\Ra\Delta)^\circ$. Then $\Lambda,\Gamma\Ra\Delta$ is provable in \logic{LGP} by a \system{LGP} deduction in which the  rules \(!\), \(\op{L}{}\), \(\op{D}{}^0\), or \(\op{D}{}^1\) do not occur.  
\end{lemma}
\begin{proof}
    By induction on the number of formulas in \(\Gamma\Rightarrow\Delta\). The basis case is trivial. For the inductive step, assume \(\Gamma, (\Gamma\Rightarrow\Delta)^\circ\Rightarrow \Delta\) are provable (by hypothesis).      
    Since   \(A\Rightarrow A\),  we can derive \(\Gamma, ( \Gamma\Rightarrow\Delta, A)^\circ\Rightarrow \Delta, A\). 
\end{proof}

 Let \(\Omega\) be the sequence of sequents \(\Gamma_1\Rightarrow\Delta_1,\ldots,\Gamma_n\Rightarrow\Delta_n\), and  \(\Lambda\) be the sequence of formulas \((\Gamma_1\Rightarrow\Delta_1)^\circ, \ldots,  (\Gamma_n\Rightarrow\Delta_n)^\circ\). According to Lemma~\ref{local-premise}, for each \(i=1,\ldots, n\), there exists a \system{LGP} deduction of  $\Lambda, \Gamma_i\Ra\Delta_i$; let \(a_i\) be the exponent of one such deduction.  We call \(a_i\) the \emph{index of}  \(\Gamma_i\Rightarrow\Delta_i\) \emph{relative to} \(\Omega\). Each \(a_i\) is then closed and contains no occurrences  of \(!\), \(\op{L}{}\), \(\op{D}{}^0\), or \(\op{D}{}^1\).

\begin{definition}
    Given a variable assignment \(\alpha\) from variables to integers,  it can be extended to a map \(\overline{\alpha}\) on terms as follows, where \(s, u\) are arbitrary terms: \textup{(1)} $\overline{\alpha}(c)=1$ if $c$ is a constant; \textup{(2)} $\overline{\alpha}(x)=\alpha(x)$ if \(x\) is a variable; \textup{(3)} $\overline{\alpha}(\mathbf{X}s)=\overline{\alpha}(s)$ if $\mathbf{X}$ is a unary operator other than $\mathbf{W}_L$, $\mathbf{Z}_L$, $\mathbf{N}_L$, $\mathbf{N}_R$, and $\mathbf{I}_R$; \textup{(4)}  $\overline{\alpha}(\mathbf{X}s)=\overline{\alpha}(s)+1$ if $\mathbf{X}$ is $\mathbf{W}_L$, $\mathbf{N}_L$; \textup{(5)} $\overline{\alpha}(\mathbf{X}s)=\overline{\alpha}(s)-1$ if  $\mathbf{X}$ is  $\mathbf{Z}_L$, $\mathbf{N}_R$,  and $\mathbf{I}_R$; \textup{(6)} $\overline{\alpha}(\mathbf{J}_Rsu)=\overline{\alpha}(\mathbf{A}_Lsu)=\overline{\alpha}(s)$; (7) $\overline{\alpha}(\mathbf{I}_Lsu)=\overline{\alpha}(s)+\overline{\alpha}(u)$.  
\end{definition}

A variable assignment \(\alpha\) is \emph{relative to} a sequence of exponential sequents  \(\Gamma_1\Rightarrow\Delta_1,\ldots,\Gamma_n\Rightarrow\Delta_n\) with variable exponents  \(x_1,\ldots,x_n\) when \(\alpha(x_i)\) equals the number of formulas in \(\Gamma_i\) for each \(i\). For any \system{LGP} deduction of  \(\Gamma{\Rightarrow}\Delta\) with exponent \(t\) from the sequence, and  any \(\alpha\) relative to the sequence, it is easy to check by induction on the deduction that \(\overline{\alpha}(t)\) equals the number of formulas in \(\Gamma\). Recall that deductions are assumed to be schematic, so two assumptions sharing the same exponent have the same number of antecedent formulas. Hence the notion of \(\alpha\) being relative to the assumptions of a deduction is well-defined.

\begin{definition}\label{res_var_ass}
 Let \(\alpha\) be an assignment relative to a sequence of exponential sequents \(\Gamma_1\Rightarrow\Delta_1,\ldots,\Gamma_n\Rightarrow\Delta_n\) with respective variable exponents \(x_1,\ldots, x_n\),  let \(\Omega\) be the underlying sequents   \(\Gamma_1\Rightarrow\Delta_1,\ldots,\Gamma_n\Rightarrow\Delta_n\), and, for each \(i=1,\ldots,n\), let \(a_i\) be the index of \(\Gamma_i \Rightarrow \Delta_i\) relative to \(\Omega\).  
We define \(t^\alpha\) recursively on terms \(t\) as follows: \\
 {\small
$\begin{array}{lll}
       t^\alpha =&(\mathbf{E}_L\mathbf{W}_L)^nc&\text{ if }t\text{ is a constant }c;\\
&(\op{R}{L}\op{L}{})^na_i &\text{ if }t\text{ is }x_i,\text{ for some }i=1,\ldots,n;\\
&y &\text{ if }t\text{ is a variable }y\text{ other than }x_1, \ldots, x_n;\\
&\mathbf{X}s^\alpha &\text{ if }t\text{ is }\mathbf{X}s \text{ for unary operator \(\mathbf{X}\)  other than }\mathbf{R}_L;\\
&\mathbf{X}s^\alpha u^\alpha &\text{ if }t\text{ is }\mathbf{X}su\text { for     binary   operator }\mathbf{X} \text{ other than }\op{I}{L},\\
&&\quad +,\text{ and }\cdot;\\
&\mathbf{R}_L(\overline{\alpha}(s),n)s^\alpha &\text{ if }t\text{ is }\mathbf{R}_Ls;\\
&\op{I}{L}(\overline{\alpha}(s), \overline{\alpha}(u){-}1, n)s^\alpha u^\alpha &\text{ if }t\text{ is }\op{I}{L}su;\\
&(s^\alpha +u^\alpha )&\text{ if }t\text{ is }(s+u)\text;\\
&(s^\alpha \cdot u^\alpha )&\text{ if }t\text{ is }(s\cdot u). \\
        \end{array}$
}\\[4pt] 

  Given  \(\alpha\), we define a derived map  \(\hat{\alpha}\) on terms  by
\[
t^{\hat{\alpha}} :=
\begin{cases}
\operatorname{App}(!\overrightharp{x},\, \operatorname{App}(\overrightharp{w}^{\hat{\alpha}},\, s^\alpha)), & \text{if \(t\) is}\, \operatorname{App}(\overrightharp{w},\, s);\\
s^{\hat{\alpha}} + u^{\hat{\alpha}}, & \text{if \(t = s+u\),}
\end{cases}
\]
where \(\overrightharp{x}\) is \(x_1,\ldots,x_n\), \(\overrightharp{w}\) is \(w_1,\ldots,w_m\) for some \(0\leq m\),  \(\overrightharp{w}^{\hat{\alpha}}\) is \(w_1^{\hat{\alpha}},\ldots,w_m^{\hat{\alpha}}\), and \(\cdot\) is not the main operator of \(s\) (note that \(s\) is transformed by \(\alpha\), not \(\hat{\alpha}\)).  

\vspace*{2pt}
We further extend \((\cdot)^{\hat{\alpha}}\) to  formulas  by replacing each term occurrence with its image, so that it is a term-modifying map; in particular,  
\[
(t{:}A)^{\hat{\alpha}} = t^{\hat{\alpha}} : A^{\hat{\alpha}}.
\]
Finally, we extend \((\cdot)^{\hat{\alpha}}\) to sequences of formulas, and hence to
sequents, by applying it  to each formula.
\end{definition}

\begin{theorem}\label{squeeze}
    Let \(\Gamma_1\Rightarrow\Delta_1,\ldots,\Gamma_n\Rightarrow\Delta_n\) be  a sequence of exponential sequents with respective exponent variables \(x_1,\ldots, x_n\), and  let \(\alpha\) be the assignment relative to the sequence. Suppose there is a \system{LGP} deduction \(\mathcal{D}\) of \(\Gamma\Rightarrow\Delta\) with exponent \(t\) from the sequence. 
    Then  the exponential sequent \(\Gamma^{\hat{\alpha}}, \overrightharp{x}{:}\Lambda^{\hat{\alpha}}\Rightarrow\Delta^{\hat{\alpha}}\)  with exponent \(t^{\alpha}\)  has  a \system{LGP} deduction, where  \(\Lambda\) is the sequence of formulas \((\Gamma_1\Rightarrow\Delta_1)^\circ, \ldots,  (\Gamma_n\Rightarrow\Delta_n)^\circ\).    
\end{theorem}
\begin{proof}
    We prove  by induction on the structure of the exponent \(t'\).  For any exponential sequent \(\Gamma'{\Rightarrow}\Delta'\) with exponent \(t'\) appearing in \(\mathcal{D}\), we show that the translated  sequent \(\Gamma'^{\hat{\alpha}},\overrightharp{x}{:}\Lambda^{\hat{\alpha}}{\Rightarrow}\Delta'^{\hat{\alpha}}\) with exponent \(t'^\alpha\) has a deduction.\\
    Case \(c\), where \(c\) is a constant. Suppose  the upper sequent is the initial sequent \(A\Rightarrow A\) with  exponent \(c\). Then we obtain 
    \begin{prooftree}
        \AxiomC{\(A^{\hat{\alpha}}\Rightarrow A^{\hat{\alpha}}\, \strut^c\)}
        \doubleLine
        \UnaryInfC{\(A^{\hat{\alpha}}, \overrightharp{x}{:}\Lambda^{\hat{\alpha}}\Rightarrow A^{\hat{\alpha}}\ \strut^{(\mathbf{E}_L\mathbf{W}_L)^nc}\)}
    \end{prooftree}    
    Case \(x_i\).  Suppose \(\Gamma_i{\Rightarrow}\Delta_i\) with exponent \(x_i\) appears as a top  sequent in \(\mathcal{D}\). By Lemma~\ref{local-premise},  the sequent \(\Lambda, \Gamma_i{\Rightarrow}\Delta_i\) has a deduction with exponent \(a_i\) (as given in the definition of \(\hat{\alpha}\), the index of this sequent).  Since \(\hat{\alpha}\) is a term-modifying map  and \(a_i\) contains no occurrences of \(!\), \(\op{L}{}\), \(\op{D}{}^0\), or \(\op{D}{}^1\), by Lemma~\ref{term-modifying},    the sequent \(\Lambda^{\hat{\alpha}}, \Gamma_i^{\hat{\alpha}}\Rightarrow \Delta_i^{\hat{\alpha}} \) with exponent \(a_i\) also has a deduction. Therefore   
       \begin{prooftree}
        \AxiomC{\(\Lambda^{\hat{\alpha}}, \Gamma_i^{\hat{\alpha}}\Rightarrow \Delta_i^{\hat{\alpha}}\, \strut^{a_i}\)}
        \doubleLine
        \UnaryInfC{\(\Gamma_i^{\hat{\alpha}},\overrightharp{x}{:} \Lambda^{\hat{\alpha}}\Rightarrow \Delta_i^{\hat{\alpha}}\ \strut^{(\op{R}{L}\op{L}{})^na_i}\)}
    \end{prooftree}  
For the remaining cases, we discuss only some  representative cases.\\[4pt]  
Case \(\op{R}{L}s\). Suppose that \(A, \Theta\Rightarrow \Xi \ \strut^{s}\) is the upper exponential sequent of an application of \(\op{R}{L}\)-rule in   \(\mathcal{D}\). By the induction hypothesis, we have a deduction of the translated upper sequent \(A^{\hat{\alpha}},  \Theta^{\hat{\alpha}},\overrightharp{x}{:} \Lambda^{\hat{\alpha}}\Rightarrow \Xi^{\hat{\alpha}}\ \strut^{s^{\alpha}}\). Note that \(\overline{\alpha}(s)\) is the number of formulas in the sequence \(A, \Theta\). Extending this deduction as follows, we obtain a deduction of the translated lower sequent:  
\begin{prooftree}
        \AxiomC{\(A^{\hat{\alpha}},  \Theta^{\hat{\alpha}},\overrightharp{x}{:} \Lambda^{\hat{\alpha}}\Rightarrow\Xi^{\hat{\alpha}}\ \strut^{s^{\alpha}}\)}
        \UnaryInfC{\(  \Theta^{\hat{\alpha}},A^{\hat{\alpha}},\overrightharp{x}{:} \Lambda^{\hat{\alpha}}\Rightarrow \Xi^{\hat{\alpha}}\ \strut^{\mathbf{R}_L(\overline{\alpha}(s),n)s^\alpha}\)}
    \end{prooftree}  
 Case \(\op{I}{L}su\).  Suppose that  $\Theta,\Ra\Xi, A\ \strut^{s}$ and $B, \Pi\Ra\Sigma\ \strut^{u}$ are the upper exponential sequents of an application of the \(\op{I}{L}\)-rule. By the induction hypothesis, there are deductions of the translations of these two upper exponential sequents.  Hence the translated lower sequent is deducible by the following extension:
\begin{prooftree}
\AxiomC{ \(\Theta^{\hat{\alpha}},\overrightharp{x}{:} \Lambda^{\hat{\alpha}}\Rightarrow \Xi^{\hat{\alpha}}, A^{\hat{\alpha}}\ \strut^{s^{\alpha}}\)}
\AxiomC{ \(B^{\hat{\alpha}}, \Pi^{\hat{\alpha}},\overrightharp{x}{:} \Lambda^{\hat{\alpha}}\Rightarrow \Sigma^{\hat{\alpha}}\ \strut^{u^{\alpha}}\)}
\BinaryInfC{ \((A\rightarrow B)^{\hat{\alpha}}, \Theta^{\hat{\alpha}},\Pi^{\hat{\alpha}},\overrightharp{x}{:} \Lambda^{\hat{\alpha}}\Rightarrow \Xi^{\hat{\alpha}}, \Sigma^{\hat{\alpha}}\ \strut^{\op{I}{L}(\overline{\alpha}(s), \overline{\alpha}(u){-}1, n)s^\alpha u^\alpha}\)}
\end{prooftree}
Note that \(\overline{\alpha}(u){-}1\) equals the number of formulas in \(\Pi\).\\[4pt] 
 Case \(\op{D}{}^0s\).     
    Suppose that 
    \begin{prooftree}
        \AxiomC{ 
    \( \Theta\Rightarrow \Xi, v{:}A\ \strut^{s}\) }
    \UnaryInfC{ 
    \( \Theta\Rightarrow \Xi, (v+w){:}A\ \strut^{s}\) }
    \end{prooftree}
    is an application of the \(\op{D}{}^0\)-rule. Its translation is again an instance of the  \(\op{D}{}^0\)-rule: 
\begin{prooftree}
        \AxiomC{\(\Theta^{\hat{\alpha}},\overrightharp{x}{:} \Lambda^{\hat{\alpha}}\Rightarrow \Xi^{\hat{\alpha}},{v^{\hat{\alpha}}}{:}A^{\hat{\alpha}}\ \strut^{s^{\alpha}}\)}
        \UnaryInfC{\(\Theta^{\hat{\alpha}},\overrightharp{x}{:} \Lambda^{\hat{\alpha}}\Rightarrow \Xi^{\hat{\alpha}},[{v^{\hat{\alpha}}{+}w^{\hat{\alpha}}}]{:}A^{\hat{\alpha}}\ \strut^{\op{D}{}^0s^{\alpha}}\)}
    \end{prooftree} 
     The case of \(\op{D}{}^1s\) is analogous.\\[4pt]  
 Case \(!s\).  Suppose that  
    \begin{prooftree}
        \AxiomC{$\overrightharp{v}{:}\overrightharp{A} \Rightarrow B\ \strut^{s}$}
\UnaryInfC{$\overrightharp{v}{:}\overrightharp{A}\Rightarrow  \operatorname{App}(!\overrightharp{v}, s){:}B\ \strut^{!s}$}
    \end{prooftree}
    is an application of the \(!\)-rule. By  the induction hypothesis, this yields  
\begin{prooftree}
        \AxiomC{\((\overrightharp{v}{:}\overrightharp{A})^{\hat{\alpha}},\overrightharp{x}{:} \Lambda^{\hat{\alpha}}\Rightarrow  B^{\hat{\alpha}}\ \strut^{s^{\alpha}}\)}
        \UnaryInfC{\((\overrightharp{v}{:}\overrightharp{A})^{\hat{\alpha}},\overrightharp{x}{:} \Lambda^{\hat{\alpha}}\Rightarrow  \operatorname{App}(!\overrightharp{v}^{\hat{\alpha}}!\overrightharp{x},\,s^{\alpha}){:}B^{\hat{\alpha}}\ \strut^{!s^{\alpha}}\)}
    \end{prooftree} 
Since \(\operatorname{App}(!\overrightharp{v},\, s)\) is not a sum, thus

\begin{center}
     \(\operatorname{App}(!\overrightharp{v}^{\hat{\alpha}}!\overrightharp{x},\,s^{\alpha})
     =\operatorname{App}(!\overrightharp{x},\, \operatorname{App}(!\overrightharp{v}^{\hat{\alpha}},\,s^{\alpha}))
     =(\operatorname{App}(!\overrightharp{v},\, s))^{\hat{\alpha}}\)
\end{center}
\end{proof}

\begin{corollary}[Internalization]\label{internalization}
    If \(\Gamma\Rightarrow\Delta\) is provable in \logic{LGP} from assumptions \(\Gamma_1{\Rightarrow}\Delta_1,\ldots,\Gamma_n{\Rightarrow}\Delta_n\)
    then there is a term-modifying map \((\cdot)^*\), a sequence of variables \(\overrightharp{x}\) of  \(x_1,\ldots, x_n\),  and a term \(t\) such that \(\vdash_{\logic{LGP}} \overrightharp{x}{:}\Lambda^*\Rightarrow t{:}(\Gamma^*\Rightarrow\Delta^*)^\circ \),  where \(\Lambda\) is the sequence of formulas \((\Gamma_1{\Rightarrow}\Delta_1)^\circ,\ldots,(\Gamma_n{\Rightarrow}\Delta_n)^\circ\). 
\end{corollary}

When  each sequent \(\Gamma_i\Rightarrow\Delta_i\) contains only sentential letters, we can get  cleaner results: \(\Lambda^{\hat{\alpha}}{=}\Lambda{=}\Lambda^*\). Moreover, under this condition,  Theorem~\ref{squeeze} and Corollary~\ref{internalization} still hold in the system with initial sequents restricted to sentential letters.  Note that  the generality of initial sequents matters in the proof of Theorem~\ref{squeeze}  only in the Case \(x_i\), which depends on Lemma~\ref{local-premise}, and it remains valid for the restricted system if the relevant sequent contains only sentential letters.  

 The internalization property also extends to  deductions in $\system{LGP}+\mathbf{Cut}$. It suffices to extend the map \(\alpha\) in Definition~\ref{res_var_ass} to terms  built up from the operator \(\op{C}{}\), 
 by defining \(\alpha(\op{C}{}su)=\op{C}{}(\overline{\alpha}(s),\overline{\alpha}(u){-}1,n)st\), where 
 \[\g{C}{}(n,m,k)=(\op{R}{L})^{m{+}k}\g{E}{L}(k,m,{n{+}1})\g{T}{L}(k,m,n{+}1)(\op{R}{L})^{n+1}\op{C}{}\] 
 The remainder of the proof proceeds as before; it remains to consider the case corresponding to the 
\(\op{C}{}\)-operator.  

\section{Proof Realization}\label{realization}
One advantage of formulating an explicit counterpart of \logic{S4} for Gentzen style sequent proofs, rather than Hilbert-style proofs is that  the realization procedure can be carried out directly on a whole \logic{S4} proof. As shown in  \cite{wang2014non}, direct  realization into \logic{LP} proofs is possible only for  a proper subclass of Hilbert-style $\mathsf{S4}$ proofs, called \emph{non-circular proofs}. However, no structural result currently shows that every Hilbert-style proof can be transformed into such a proof, and hence guarantees that every \logic{S4} theorem has a non-circular one. By contrast, for Gentzen-style sequent systems, direct realization applies to cut-free sequent proofs, and cut-elimination is a well-established structural result for standard  \logic{S4} sequent calculi.  

The modal logic language under consideration has the same grammar as that of  \logic{LP}- or \logic{LGP}-formulas, with \(t{:}A\) replaced by \(\Box A\). 
If we disregard the exponents in \system{LGP(S4)} and view proof-term rules as modal rules by treating the indicated proof terms as the modal operator \(\Box\), we obtain a Gentzen-style system of modal formulas. Furthermore, we can dispense with the ineffective modal rules corresponding to the $\mathbf{D}$-rules. Adjoining the cut rule to this system yields  \logic{GS4}.  
Then its modal rules are the following:
\begin{center}
   \AxiomC{$A,\Gamma\Rightarrow\Delta$}\LeftLabel{$\mathsf{L}\Box$}
\UnaryInfC{$\Box A,\Gamma\Rightarrow\Delta$}
\DisplayProof\ \hspace{16pt}
\AxiomC{$\Box A_1,\mydots,\Box A_n\Rightarrow A$}\LeftLabel{$\mathsf{R}\Box$}
\UnaryInfC{$\Box A_1,\mydots,\Box A_n\Rightarrow  \Box A$}
\DisplayProof 
\end{center}

The system \logic{GS4} is largely standard in its treatment of connectives and structural properties  (see \cite{curry1952elimination,Troelstra2000}). Its distinguishing feature  is the introduction of the 
 \op{R}{}-rules, together with
modifications related to them. However, since the permutation rule is 
derivable, the key properties of the original system are retained. A sequent of modal formula is \logic{GS4}-\emph{provable} if
it has a \logic{GS4}-\emph{deduction}, where deductions are understood with respect to the initial sequents and rules of \logic{GS4}.  

\begin{theorem}
\begin{enumerate}
\item If a sequent of modal formulas is \logic{GS4}-provable, then it has a \logic{GS4} deduction whose initial sequents consist of sentential letters.  
    \item The cut elimination theorem holds for \logic{GS4}.  
\end{enumerate}
\end{theorem}

To make the realization procedure even more direct, we consider a 
variant of \system{LGP(S4)} as an intermediate system in which the separate $!$-rule and $\mathbf{D}$-rules are  combined to form the following single $\mathbf{D}!$-rule: 

\begin{prooftree}
\AxiomC{$s_1{:} A_1,\ldots,s_n{:} A_n\Rightarrow A\ \strut^{u}$}
\UnaryInfC{$s_1{:} A_1,\ldots,s_n{:} A_n\Rightarrow \sum(\operatorname{App}(!\overrightharp{s}, u)){:} A\ \strut^{!u}$}
\end{prooftree}
where \(\sum(\operatorname{App}(!\overrightharp{s}, u))\) denotes a sum in which \(\operatorname{App}(!\overrightharp{s}, u)\)  is one of the summands, including the trivial case where the sum contains only \(\operatorname{App}(!\overrightharp{s}, u)\).  
Here  \(\operatorname{App}(!\overrightharp{s}, u)\)  is designated as the eigen-term of the rule, while any additional summands in the sum are characteristic terms. 
We call this system \(m\)-\system{LGP(S4)}.   
With this modification, every rule in  \logic{GS4} has an exact counterpart in \(m\)-\system{LGP(S4)}, with $\mathsf{L}\Box$ corresponding to $\mathbf{L}$ and $\mathsf{R}\Box$ corresponding to $\mathbf{D}!$.

By a realization \(r\) on a \logic{GS4} deduction \(\mathcal{D}\), we mean an assignment of \logic{LGP}-terms to each occurrence of  \(\Box\) in the deduction, and to each occurrence of a sequent in the deduction. 
Extending $r$ to the entire deduction $\mathcal{D}$ yields the realized deduction 
$\mathcal{D}^r$. In order for \(\mathcal{D}^r\) to be a deduction, related \(\Box\) occurrences in \(\mathcal{D}\) need to be assigned the same term. A brief inspection reveals that the \(\Box\) occurrences in the endsequent are not related to each other (cf. Observation~\ref{independent} in Section~\ref{properties}). Hence assigning a term to a \(\Box\) in the endsequent and to all its related \(\Box\) occurrences in  \(\mathcal{D}\) leaves all other \(\Box\) occurrences in the endsequent unaffected.

\begin{theorem}[Proof Realization Theorem I]\label{m-realization}
    Given a tree \(\mathcal{D}\) of sequents of modal formulas, \(\mathcal{D}\) is a cut-free \logic{GS4} deduction with the initial sequents restricted to sentential letters if and only if there is a realization \(r\) on \(\mathcal{D}\), such that \(D^r\) is an \(m\)-\system{LGP} deduction where the initial sequents also restricted to sentential letters.  
\end{theorem}
\begin{proof}
   The direction from right to left is routine. For the other direction, we generate a realization \(r\) on \(\mathcal{D}\) through the following steps.\\ 
   Step 1. Assign term constants to each occurrence of an initial sequent in \(\mathcal{D}\). \\
   Step 2. From top to bottom, assign terms to all remaining sequents such that every lower sequent of a rule is assigned a term that is applying the rule's corresponding term operator to the term(s) already assigned to the rule's upper sequent(s).       
   For example, if the upper sequent of a \(\mathsf{R}\Box\)-rule in \(\mathcal{D}\) is assigned a term \(t\), the lower sequent is assigned \(!t\).\\
   Step 3. For each negative occurrence of \(\Box\) in the endsequent of \(\mathcal{D}\), assign a variable to it and to all its related occurrences  in \(\mathcal{D}\).\\
   Step 4. For every occurrence of an \(\mathsf{R}\Box\)-rule in \(\mathcal{D}\), label the principal \(\Box\) occurrence  (i.e.\ the outer \(\Box\) of \(\Box A\) in the lower sequent), with the term $\operatorname{App}(!\overrightharp{s},t)=(!s_n{\cdot}(!s_{n-1}{\cdot}({\cdots}(!s_1{\cdot}t))\mydots)$, where each \(s_i\) is the term assigned to the negative outer \(\Box\) occurrence of \(\Box A_i\) in the rule, and \(t\) is the term assigned to the upper sequent of the rule.\\
   Step 5.  For each positive \(\Box\) occurrence  in the endsequent of \(\mathcal{D}\) and all its related occurrences, assign a fixed term of the form \(t_1{+}\ldots{+}t_n\) (parenthesized arbitrarily), where  \(t_1,\ldots,t_n\) are all the labels (with repetition) of those \(\Box\) occurrences related to it that bear a label; if  no such related occurrence of \(\Box\) bears a label, assign a fresh variable to this \(\Box\) occurrence and its related occurrences.

   The procedure  terminates because \(\mathcal{D}\) is finite and all \(\Box\) occurrences in the endsequent are independent of each other. Furthermore, since \(\mathcal{D}\) is cut-free, every \(\Box\)  occurrence  and every sequent in \(\mathcal{D}\) is assigned a term. It is then  straightforward to verify that under this realization \(r\), \(\mathcal{D}^r\) is an \(m\)-\system{LGP} deduction. In particular, within the term \(t_1{+}\ldots{+}t_n\) assigned to the principal  \(\Box\) occurrence of an \(\mathsf{R}\Box\)-rule, the label of that occurrence is designated as the eigen-term of the corresponding \(\mathbf{D}!\)-rule in \(\mathcal{D}^r\).  
\end{proof}
Some remarks. 
\begin{enumerate}
    \item An \logic{LGP} formula is \emph{normal} if every negative front term is a variable, and  \emph{strictly normal} if distinct negative  front term occurrences are assigned distinct variables. An \logic{LGP} formula is \emph{structural} if every positive front term is a collective term. These notions can naturally extend to  sequents and  deductions. A realization \(r\) on \(\mathcal{D}\) is \emph{normal} (\emph{strictly normal}, \emph{structural}) if the resulting \(\mathcal{D}^r\) is normal (strictly normal, structural). The realization produced by the procedure above is normal and structural.  If in Step 3,  distinct negative modal operator occurrences are assigned different variables, the resulting realization is strictly normal. 
    \item The procedure above reinforces an argument--result view of modal operators. Negative \(\Box\) occurrences are first assigned variables, while positive ones are subsequently  assigned sums of pure terms, each representing a result constructed from these variables as arguments along a particular derivation path.  
\item The concept of injective and unfolded deductions (see Definition~\ref{unfolded}, and the observations before it)  can be adapted to \(m\)-\system{LGP}   and to other \system{LGP} variant systems. Refining the assignment of term constants in Step 1 to ensure each initial sequent receives a distinct constant yields an injective unfolded deduction. 
The procedure as stated, however, generates unfolded deductions more generally, without the injectivity requirement.
 \item For Step 5, a more economical approach is to assign a positive \(\Box\) in the endsequent and all its related occurrences a fixed term \(t_1{+}\ldots{+}t_n\), where  \(t_1,\ldots,t_n\)  are the \emph{distinctive} labels of those \(\Box\) occurrences related to the positive \(\Box\) in the endsequent that bear a label. The folded deduction in Example~\ref{E:folded}  can be understood as the result of applying such a realization procedure on a \logic{GS4} deduction. 
 Applying the current procedure to the same  \logic{GS4} deduction, we obtain      
\end{enumerate}
\begin{exmp}\label{E:unfolded}
    {\footnotesize 
\[\AxiomC{\(p{\Rightarrow}p\, \strut^{c}\)}
    \UnaryInfC{\(x{:}p{\Rightarrow}p\, \strut^{\op{L}{}c}\)}
    \UnaryInfC{\(x{:}p{\Rightarrow}(\operatorname{App}(!x, \op{L}{}c){+}\operatorname{App}(!x, \op{L}{}c)){:}p\, \strut^{!\op{L}{}c}\)}
    \UnaryInfC{\(x{:}p{\Rightarrow}(\operatorname{App}(!x, !\op{L}{}c){+}\operatorname{App}(!x, !\op{L}{}c)){:}s{:}p\, \strut^{!!\op{L}{}c}\)}
            \AxiomC{\(p{\Rightarrow}p\, \strut^{c}\)}
            \UnaryInfC{\(x{:}p{\Rightarrow}p\, \strut^{\op{L}{}c}\)}
            \UnaryInfC{\(x{:}p{\Rightarrow}(\operatorname{App}(!x, \op{L}{}c){+}\operatorname{App}(!x, \op{L}{}c)){:}p\, \strut^{!\op{L}{}c}\)}
            \UnaryInfC{\(x{:}p{\Rightarrow}(\operatorname{App}(!x, !\op{L}{}c){+}\operatorname{App}(!x, !\op{L}{}c)){:}s{:}p\, \strut^{!!\op{L}{}c}\)}
    \BinaryInfC{\((x{:}p\vee x{:}p){\Rightarrow}(\operatorname{App}(!x, !\op{L}{}c){+}\operatorname{App}(!x, !\op{L}{}c)){:}s{:}p\, \strut^{\op{A}{L}!!\op{L}{}c!!\op{L}{}c}\)}\DisplayProof\]
} where \(s=(\operatorname{App}(!x, \op{L}{}c){+}\operatorname{App}(!x, \op{L}{}c))\). 
\end{exmp}  
\begin{enumerate}[resume]
 \item Each approach has its advantages. In the \emph{economical} approach, boxes are realized by simpler terms, but two eigen-terms of the same shape can be related to the same summand of a term, making it possible for two eigen-terms to be related to each other. By contrast, the \emph{exhaustive} approach (the current approach in Step 5) assigns different eigen-terms to different summands in a term; thus, even though two occurrences of a sum might be related to each other, no eigen-terms are related to each other in the resulting deduction. Hence, no proof-term operators of distinct inference rules are related (cf. Lemma~\ref{L:unfolded}). 
\end{enumerate}

\begin{lemma}\label{pre-proof_realization} 
    Let \(\mathcal{D}\) be a \logic{GS4} deduction and let \(r\) be the realization on \(\mathcal{D}\) generated by the procedure in Theorem~\ref{m-realization}. Then the \(m\)-\system{LGP} deduction \(\mathcal{D}^r\)  can be transformed into a \system{LGP} deduction, in which every \(\mathbf{D}!\)-rule is replaced by  the derived rule \(\mathbf{D}^{i_1}\ldots\mathbf{D}^{i_n}!\) (where \(i_1\), \ldots, \(i_n\in\{0,1\}\)). 
\end{lemma}
\begin{proof}
Every \(m\)-\system{LGP} deduction can be viewed as a deduction in \system{LGP}\(+\mathbf{D}!\). We provide a procedure to transform an unfolded  \system{LGP}\(+\mathbf{D}!\) deduction \(\mathcal{E}\) (such as  \(\mathcal{D}^r\)), into one with fewer applications of  \(\mathbf{D}!\). By iterating this procedure, \(\mathcal{E}\) is eventually transformed into  a \system{LGP} deduction. 

Suppose \(\mathcal{E}\) contains an application of \(\op{D}{}!\) as shown on the left below:\\ 
\[\AxiomC{$\overrightharp{s}{:}\overrightharp{A}\Rightarrow A\ \strut^{u}$}
\UnaryInfC{$\overrightharp{s}{:}\overrightharp{A}\Rightarrow \sum(\operatorname{App}(!\overrightharp{s}, u)){:}A\ \strut^{!u}$}\DisplayProof \quad \leadsto \quad
\AxiomC{$\overrightharp{s}{:}\overrightharp{A}\Rightarrow A\ \strut^{u}$}
\UnaryInfC{$\overrightharp{s}{:}\overrightharp{A}\Rightarrow \operatorname{App}(!\overrightharp{s}, u){:}A\ \strut^{!u}$}
\doubleLine
\UnaryInfC{$\overrightharp{s}{:}\overrightharp{A}\Rightarrow \sum(\operatorname{App}(!\overrightharp{s}, u)){:}A\ \strut^{\mathbf{D}^{i_1}\ldots\mathbf{D}^{i_n}!u}$}
\DisplayProof\]\\
\noindent If \(\sum(\operatorname{App}(!\overrightharp{s}, u))\) is a non-trivial sum, we can find a suitable sequence of \(\mathbf{D}\)-operators \(\mathbf{D}^{i_1}, \ldots, \mathbf{D}^{i_n}\) such that the \(\op{D}{}!\) becomes the derived rule shown on the right.  
If  \(\sum(\operatorname{App}(!\overrightharp{s}, u))\) is trivial, 
the rule is already a \(!\)-rule.

To eliminate this application of \(\mathbf{D}!\): 
\begin{enumerate}
    \item Substitute \(\mathbf{D}^{i_1}\ldots\mathbf{D}^{i_n}!\) for all  \(!\)-operator in \(\mathcal{E}\) that are related to the \(!\)-operator  of this rule.
    \item Replace the rule application itself with the derived rule shown on the right. 
\end{enumerate}
 
Since \(\mathcal{E}\) is unfolded, substituting for all the \(!\)-operators that are related to this rule's operator leaves all other inference rules in \(\mathcal{E}\) unaffected. Thus, this produces an unfolded \system{LGP}\(+\mathbf{D}!\) deduction with strictly fewer applications of \(\mathbf{D}!\).
\end{proof}
The following is the result of applying the above transformation to Example~\ref{E:unfolded}. 
\begin{exmp}\label{E:Realization-unfolded}
    {\footnotesize 
\[\AxiomC{\(p{\Rightarrow}p\, \strut^{c}\)}
    \UnaryInfC{\(x{:}p{\Rightarrow}p\, \strut^{\op{L}{}c}\)}\doubleLine
    \UnaryInfC{\(x{:}p{\Rightarrow}(\operatorname{App}(!x, \op{L}{}c){+}\operatorname{App}(!x, \op{L}{}c)){:}p\, \strut^{a}\)}\doubleLine
    \UnaryInfC{\(x{:}p{\Rightarrow}(\operatorname{App}(!x, a){+}\operatorname{App}(!x, b)){:}s{:}p\, \strut^{\mathbf{D}^0!a}\)}
            \AxiomC{\(p{\Rightarrow}p\, \strut^{c}\)}
            \UnaryInfC{\(x{:}p{\Rightarrow}p\, \strut^{\op{L}{}c}\)}\doubleLine
            \UnaryInfC{\(x{:}p{\Rightarrow}(\operatorname{App}(!x, \op{L}{}c){+}\operatorname{App}(!x, \op{L}{}c)){:}p\, \strut^{b}\)}\doubleLine
            \UnaryInfC{\(x{:}p{\Rightarrow}(\operatorname{App}(!x, a){+}\operatorname{App}(!x, b)){:}s{:}p\, \strut^{\mathbf{D}^1!b}\)}
         \BinaryInfC{\((x{:}p\vee x{:}p){\Rightarrow}(\operatorname{App}(!x, a){+}\operatorname{App}(!x, b)){:}s{:}p\, \strut^{\op{A}{L}\mathbf{D}^0!a\mathbf{D}^1!b}\)}\DisplayProof\]
}  where \(s=(\operatorname{App}(!x, \op{L}{}c){+}\operatorname{App}(!x, \op{L}{}c))\), \(a=\mathbf{D}^0!\mathbf{L}c\), and  \(b=\mathbf{D}^1!\mathbf{L}c\) 
\end{exmp}

\noindent Note that if   \(\mathcal{E}\) is  a normal, strictly normal, or structural deduction in Lemma~\ref{pre-proof_realization},  so is the resulting deduction. 

\begin{theorem}[Proof Realization Theorem II]\label{proof_realization}
Every cut-free \logic{GS4} deduction with the initial sequents restricted to sentential letters can be realized as a (normal, strictly normal, structural) \system{LGP(S4)} deduction by realizing initial sequents as initial sequents and rules as rules, with the exception that each application of $\mathsf{R}\Box$ is realized as a derived rule of the form \(\mathbf{D}^{i_1}\ldots\mathbf{D}^{i_n}!\) where \(i_1\), \ldots, \(i_n\in\{0,1\}\).
\end{theorem}

If the primary purpose is to have realization for \logic{S4}, we don't need the full machinery of \system{LGP}. Let \(\mathcal{CG}\)\logic{LGP}   (the core of \system{LGP}) be \system{LGP} with the following restrictions: 
\begin{enumerate}
    \item the initial sequents are restricted to sentential letters;
    \item the initial sequents are noraml, and a rule can only be effective when the lower sequent is normal; 
    \item the language is limited to formulas in which only collective terms can occur. 
\end{enumerate}
More specifically, the second restriction is that 1) only normal positive characteristic formula can be introduced, 2) only negative characteristic formula whose negation is normal can be introduced; 3) the characteristic term introduced by the \op{L}{}-rule is a variable. Let \(p, n, c\) refer to the three restrictions respectively, and for a system \logic{S}, we write \(\logic{S}^{\Bar{x}}\) for \(x\in\{p,n,c\}\) to mean the system \logic{S} with the restriction \(x\) lifted. Hence \(\mathcal{CG}\logic{LGP}^{\Bar{p}\Bar{n}}\) is the system  \(\mathcal{CG}\)\logic{LGP} without restrictions on initial sequents and rules, and  \(\mathcal{CG}\logic{LGP}^{\Bar{p}\Bar{n}\Bar{c}}=\system{LGP}\). Then for all the above discussed variants of \system{LGP}, and their \(m\)-variants, every \logic{GS4} deduction can be realized into a (normal, structural) deduction in these systems.
Furthermore, since every negative front term in the endsequent of a normal deduction in these systems is independent, every normal deduction in these systems can be transformed into a strictly normal deduction (cf. the observations in Section~\ref{properties}).  Internalization (Corollary~\ref{internalization}) also holds in \(\mathcal{CG}\logic{LGP}\) if the assumption sequents contain only sentential letters. 

\subsubsection*{Realizaiton for other logics} 
An important feature of the realization procedure presented here is its modularity. 
It does not depend on the system as a whole, but  on the success of individual realizations between initial sequents and between rules. Hence it can easily be adapted to other modal logics, provided that every modal rule in those logics has its explicit counterpart. Here are some examples of the correspondence:

\begin{footnotesize}
\begin{tabbing}
K4R$\Box$\=\AxiomC{$\Box A_1,\mydots,\Box A_n, A_1,\mydots, A_n\Rightarrow A$}
\UnaryInfC{$\Box A_1,\mydots,\Box A_n,\Box A_1,\mydots,\Box A_n\Rightarrow  \Box A$}
\DisplayProof\ \= 
\AxiomC{$s_1{:} A_1,\ldots,s_n{:} A_n, A_1,\ldots, A_n\Rightarrow A\ \strut^{u}$}
\UnaryInfC{$s_1{:} A_1,\ldots,s_n{:} A_n\Rightarrow  \operatorname{App}(\overrightharp{s}, u){:} A\ \strut^{!u}$}
\DisplayProof\kill
$\mathsf{DL}\Box$\>\AxiomC{$ A_1,\mydots, A_n\Rightarrow$}
\UnaryInfC{$\Box A_1,\mydots,\Box A_n\Rightarrow$}
\DisplayProof\ \>
\AxiomC{$ A_1,\mydots, A_n,\Rightarrow\ \strut^{t}$}
\UnaryInfC{$s_1{:} A_1,\mydots,s_n{:} A_n\Rightarrow\ \strut^{{\mathbf{L}_D}u}$}
\DisplayProof\\[6pt]
$\mathsf{KR}\Box$\>\AxiomC{$ A_1,\mydots, A_n\Rightarrow A$}
\UnaryInfC{$\Box A_1,\mydots,\Box A_n\Rightarrow  \Box A$}
\DisplayProof\ \>
\AxiomC{$ A_1,\mydots, A_n\Rightarrow A\ \strut^{u}$}
\UnaryInfC{$s_1{:} A_1,\mydots,s_n{:} A_n\Rightarrow  \operatorname{App}(\overrightharp{s}, u){:} A\ \strut^{!_{\mathbf{K}}u}$}
\DisplayProof\\[6pt]
$\mathsf{K4R}\Box$\>\AxiomC{$\Box A_1,\mydots,\Box A_n, A_1,\mydots, A_n\Rightarrow A$}
\UnaryInfC{$\Box A_1,\mydots,\Box A_n,\Box A_1,\mydots,\Box A_n\Rightarrow  \Box A$}
\DisplayProof\ \>
\AxiomC{$\overrightharp{s}{:}\overrightharp{A},\overrightharp{A}\Rightarrow A\ \strut^{u}$}
\UnaryInfC{$\overrightharp{s}{:}\overrightharp{A},\overrightharp{w}{:}\overrightharp{A} \Rightarrow  \operatorname{App}(!\overrightharp{s}\overrightharp{w}, u){:} A\ \strut^{!_{\mathbf{K4}}u}$}
\DisplayProof
\end{tabbing}
\end{footnotesize}
where $\overrightharp{ A}{=} A_1,\mydotss, A_n$ and $\overrightharp{s}{:}\overrightharp{A}$ and $\overrightharp{w}{:}\overrightharp{A}$ are the abbreviations of $s_1{:} A_1,\mydotss,s_n{:} A_n$  and $w_1{:} A_1,\mydotss,w_n{:} A_n$ respectively.

Let \logic{X} be one of $\mathsf{K}$, $\mathsf{KD}$, $\mathsf{KT}$, $\mathsf{K4}$, $\mathsf{KD4}$ and $\mathsf{S4}$. 
Adding a combination of the modal rules above and  the \(\mathsf{L}\Box\) and  \(\mathsf{R}\Box\) rules of \logic{S4} on top of  the sentential fragment of \logic{GS4}, we have a sequent system \logic{GX} for the modal logic \logic{X}. For each \logic{GX}, its explicit counterpart, \system{LGP(X)},  is the system \system{LGP(S4)} with the \(\mathbf{L}\)-rule and the \(!\)-rule replaced by the explicit counterparts of the modal rules in   \logic{GX}. The realization procedure can then be applied, without much modification, to these logics. 

Moreover, the procedure certainly applies to subsystems of these logics, which include, in particular,  those  obtained by dropping  some structural rules, or by allowing at most one formula in the succedent of every sequent in a deduction, or by both.  Let \logic{GY} be a subsystem of \logic{GX}  for some \logic{X}, and \system{LGP(Y)} be its counterpart,  obtained from \system{LGP(X)} by the same restrictions that give rise to \logic{GY} from \logic{GX}. 

\begin{theorem}[Generalized Proof Realization Theorem]
Every cut-free \logic{GY} deduction
with the initial sequents restricted to sentential letters can be realized as a
(normal, strictly normal, structural) \system{LGP(Y)} deduction by realizing initial sequents as initial sequents and rules as rules, with the exception that each application of $\mathsf{R}\Box$ is realized as a derived rule of the form \(\mathbf{D}^{i_1}\ldots\mathbf{D}^{i_n}!\) where \(i_1\), \ldots, \(i_n\in\{0,1\}\).
\end{theorem}

\begin{theorem}[Generalized Theorem Realization Theorem]
For a given \logic{GY}, if every theorem in $\mathsf{GY}$ has a cut-free deduction with the initial sequents restricted to sentential letters,  then a modal formula \(A\) is a $\mathsf{GY}$ theorem if and only if there is a realization $r$ on \(A\) such that $\mathsf{A}^r$ has a \system{LGP(Y)} deduction.  
\end{theorem} 

The systems  \logic{GY}  covered by these results include, among others,  proof systems for many sublogics of \logic{S4} that are proof-theoretically motivated, in which the sentential fragments are captured by the intuitionistic calculus or by various well-established substructural logical systems \cite{girard1987linear,Galatos2007,restall2002introduction}.  
If \(\bot\) is preferred for the presentation of intuitionistic logic, we can replace the negation rules in \logic{GS4} and \system{LGP(S4)} by initial sequents
  $\bot\Ra$ and  $\bot\Ra\ \strut^{f}$ ($f$ a constant), respectively.  
Context-independent versions of conjunction and disjunction rules can be included in  \system{LGP}, so the above results can be applied to more logics  founded on sentential substructural calculi. Note, however, that the appearance of the \op{R}{}-rules, together with  the corresponding system adjustments,  
makes the substructural logics obtained from the sentential fragment of 
 \system{LGP}  diverge from the standard systems. 
For example, if the \op{E}{}-rules (exchange rules)  are removed from the intuitionistic version of the fragment, 
the \op{R}{}-rules make  mutually derivable the right introduction rules that, in standard non-commutative substructural logics (see, e.g.\ \cite{lambek1958mathematics}), distinguish the different implications independently of each other. 
Such logics are sensitive to the structural rules in their originating systems, and  those where rotations are structural rules require further investigation.

\section{Conclusion}
In this paper, we introduce a perspective on \logic{LP} from which it becomes natural to study \logic{LP}-like logics whose proof-term operators are 
not restricted to those of \logic{LP} or to those induced by further modal axioms.   
It begins with the observation that $\mathsf{LP}$, while introduced for reasoning about formal arithmetical proofs, can also be understood more abstractly as a logic of Hilbert-style proof construction. This observation motivates the study of other \logic{LP}-type logics in which proof terms correspond to  proofs in different types of proof systems. We carry this idea over to Gentzen-style proofs, introducing  \logic{LGP(S4)} and its proof system \system{LGP(S4)}. An alternative direction, probably the most prominent, would be to consider natural-deduction proof systems for \logic{S4}, in which the proof terms would most likely be extensions of \(\lambda\)-terms. Regarding  applications, one might consider an arithmetical semantics for \logic{LGP(S4)}, in which terms are interpreted as formal arithmetical proofs, especially in light of existing studies of sequent systems for Peano Arithmetic \cite{girard1987proof,takeuti1987proof}, or develop a possible-world-like semantics for \logic{LGP(S4)}.

The computational interpretation of \logic{LGP(S4)} terms is another area worth investigating. 
Although the Curry-Howard Isomorphism formally connects only Hilbert-style proofs and natural-deduction proofs with term calculi that have computational interpretations, it may be read as suggesting a more general phenomenon that proofs in any genuine proof formalism possess computational content. This content is revealed by relating the process of obtaining normal proofs to the reduction rules of the corresponding terms. To establish such a connection, one first needs proof terms that represent proofs in the relevant proof formalism. The program advanced in this paper is precisely to motivate  the development of such term calculi for proofs in different proof formalisms. In the case of \logic{LGP(S4)}, it treats Gentzen-style sequent proofs as a genuine proof formalism, with terms representing sequent proofs. The remaining task is then to give a computational account of proof terms, whose operators reflect the axioms and rules of a Gentzen system. There have been investigations into the computational content of modal logic \cite{benton1998computational,davies2001modal,fairtlough1997propositional}; the realization and internalization features of \logic{LGP(S4)}, together with its computational interpretation, should add insight into these studies.

\bibliographystyle{plain}
\bibliography{Logic_of_proof}
\end{document}